\documentclass[11pt]{amsart}

\usepackage[margin=1.15in]{geometry}
\usepackage{microtype}

\usepackage{amsmath,amssymb,amsthm}
\usepackage{mathtools}
\usepackage{bm}
\usepackage{todonotes}
\usepackage{enumitem}
\usepackage[colorlinks=true,linkcolor=blue,citecolor=blue,urlcolor=blue]{hyperref}
\numberwithin{equation}{section}

\theoremstyle{plain}
\newtheorem{theorem}{Theorem}[section]
\newtheorem{lemma}[theorem]{Lemma}
\newtheorem{proposition}[theorem]{Proposition}
\newtheorem{corollary}[theorem]{Corollary}

\theoremstyle{definition}
\newtheorem{definition}[theorem]{Definition}

\theoremstyle{remark}
\newtheorem{remark}[theorem]{Remark}

\newcommand{\tensoreta}{{\bm{\mathcal{T}}}_{\!\!\eta}}
\newcommand{\tensorinveta}{{\bm{\mathcal{T}}}_{\!\!\eta}^{\,-1}}

\newcommand{\tensortemptheta}{{\bm{\mathcal{T}}_{\!\!{\nu,\theta}}}}
\newcommand{\tensorinvtemptheta}{\tensortemptheta^{\!\!\!\!\!\!\raisebox{0.3ex}{$\scriptstyle -1$}}}
\newcommand{\tensorhalftemptheta}{\tensortemptheta^{\!\!\!\!\!\!\raisebox{0.3ex}{$\scriptstyle 1/2$}}}

\usepackage{dsfont}

\newcommand{\polyconst}{\mathcal{A}_{\nu,\theta}}
\newcommand{\polygaussian}{\mathcal{M}_{\nu,\theta}}
\newcommand{\vertiii}[1]{{\left\vert\kern-0.25ex\left\vert\kern-0.25ex\left\vert #1 
    \right\vert\kern-0.25ex\right\vert\kern-0.25ex\right\vert}}

\title{The Cauchy problem for the polyatomic ES-BGK model}

\author{Hyun-Woo Jeong}
\address{Department of Mathematics, Sungkyunkwan University, Suwon 16419, Republic of Korea}
\email{hwj1222@skku.edu}

\author{Sungsu Park}
\address{Department of Mathematics, Sungkyunkwan University, Suwon 16419, Republic of Korea}
\email{ppssu@skku.edu}

\subjclass[2020]{82C40, 35Q20, 35D30, 35B45}
\keywords{polyatomic ES-BGK model, global weak solutions,
global mild solutions, tail comparison estimates,
anisotropic moment estimates}
\date{}

\begin{document}

\begin{abstract}
We study the Cauchy problem for the polyatomic ellipsoidal BGK (ES-BGK) model over the full range of relaxation parameters $(\nu,\theta)\in[-1/2,1)\times[0,1]$. At the critical pair $(\nu,\theta)=(-1/2,0)$, the standard comparison estimate between the scalar temperature and the temperature tensor breaks down. We recover the linear estimate for the Gaussian through an anisotropic moment estimate that resolves the imbalance in thermal scales arising from the anisotropy. Together with a Lipschitz estimate, this bound yields existence and uniqueness of mild solutions under suitable assumptions on the initial data. We also establish the existence of global weak solutions for non-negative initial data with finite mass and total energy. To this end, we derive the tail comparison estimate between the distribution function and its corresponding Gaussian. This leads to propagation of the uniform vanishing of both energy and value tails. Utilizing the Dunford--Pettis compactness argument, we achieve the construction of the global weak solution.
\end{abstract}

\maketitle

\section{Introduction}    \label{sec:introduction}
In this paper, we consider the Cauchy problem for the polyatomic ES-BGK model
\begin{align}    \label{eq:ES-BGK-eq}
    \begin{cases}
        \partial_t f+v\cdot\nabla_x f
        =\polyconst\bigl(\polygaussian[f]-f\bigr),
        \qquad t>0,\\
        f(0,x,v,I)=f_0(x,v,I),
    \end{cases}
\end{align}
where $f=f(t,x,v,I)$ is the distribution function of particles at position $x\in\mathbb{R}^3$ with velocity $v\in\mathbb{R}^3$ and internal energy $I^{2/\delta}$, parametrized by $I\in\mathbb{R}_+$. The fixed parameter $\delta>0$ represents the number of internal degrees of freedom. The parameter $\nu\in[-1/2,1)$ controls the anisotropy of the translational part of the Gaussian, while $\theta\in[0,1]$ governs the energy exchange between translational and internal modes. The collision frequency is given by
\begin{align*}
    \polyconst=\frac{1}{1-\nu+\nu\theta}>0.
\end{align*}
The polyatomic Gaussian $\polygaussian[f]$ is defined by
\begin{align}    \label{Eq: Poly_Gaussian}
    \polygaussian[f]
    =
    \frac{\rho\Lambda_\delta}
    {\sqrt{\det(2\pi\tensortemptheta)}\,T_\theta^{\delta/2}}
    \exp\!\left(
        -\frac12(v-U)^\intercal\tensorinvtemptheta(v-U)
        -\frac{I^{2/\delta}}{T_\theta}
    \right),
\end{align}
with the normalizing factor
\begin{align*}
    \Lambda_\delta:=
    \left(\int_{\mathbb{R}_+}e^{-I^{2/\delta}}\,\mathrm{d}I\right)^{-1}.
\end{align*}
The macroscopic density $\rho$, bulk velocity $U$, and stress tensor $\mathbf{\Theta}$ are defined by
\begin{align*}
    \rho
    &=\iint_{\mathbb{R}^3\times\mathbb{R}_+}
    f\,\mathrm{d}I\mathrm{d}v,
    \qquad
    \rho U
    =\iint_{\mathbb{R}^3\times\mathbb{R}_+}
    vf\,\mathrm{d}I\mathrm{d}v,\\
    \rho\mathbf{\Theta}
    &=\iint_{\mathbb{R}^3\times\mathbb{R}_+}
    (v-U)\otimes(v-U)f\,\mathrm{d}I\mathrm{d}v
    =\iint_{\mathbb{R}^3\times\mathbb{R}_+}
    v\otimes vf\,\mathrm{d}I\mathrm{d}v-\rho U\otimes U.
\end{align*}
The translational and internal energy densities and their corresponding temperatures are defined by
\begin{align*}
    E_{\mathrm{tr}}
    :=\iint_{\mathbb{R}^3\times\mathbb{R}_+}
    \frac12\vert v-U\vert^2f\,\mathrm{d}I\mathrm{d}v
    =\frac32\rho T_{\mathrm{tr}},
    \qquad
    E_{\mathrm{int}}
    :=\iint_{\mathbb{R}^3\times\mathbb{R}_+}
    I^{2/\delta}f\,\mathrm{d}I\mathrm{d}v
    =\frac{\delta}{2}\rho T_{\mathrm{int}}.
\end{align*}
The total thermal energy density $E_\delta$ and the corresponding temperature $T_\delta$ are given by
\begin{align*}
    E_\delta:=E_{\mathrm{tr}}+E_{\mathrm{int}}
    =\frac{3+\delta}{2}\rho T_\delta.
\end{align*}
In particular,
\begin{align*}
    T_{\mathrm{tr}}=\frac13\operatorname{tr}\mathbf{\Theta},
    \qquad
    T_\delta=\frac{3T_{\mathrm{tr}}+\delta T_{\mathrm{int}}}{3+\delta}.
\end{align*}
The temperature tensor $\tensortemptheta$ and the relaxation temperature $T_\theta$ in \eqref{Eq: Poly_Gaussian} are defined by
\begin{gather*}
    \tensortemptheta
    =\theta T_\delta\mathbf{I}
    +(1-\theta)\bigl\{(1-\nu)T_{\mathrm{tr}}\mathbf{I}
    +\nu\mathbf{\Theta}\bigr\},\\
    T_\theta
    =\theta T_\delta+(1-\theta)T_{\mathrm{int}}.
\end{gather*}

The relaxation operator satisfies the cancellation property
\begin{align*}
    \iint_{\mathbb{R}^3\times\mathbb{R}_+}
    (\polygaussian[f]-f)
    \begin{pmatrix}
        1\\
        v\\
        \frac12\vert v\vert^2+I^{2/\delta}
    \end{pmatrix}
    \,\mathrm{d}I\mathrm{d}v=0,
\end{align*}
which yields the conservation of mass, momentum, and total energy. For sufficiently regular solutions with finite entropy, the model also satisfies the entropy dissipation inequality ($H$-theorem), which was verified in \cite{andries2000gaussian}:
\begin{align*}
    \frac{\mathrm{d}}{\mathrm{d}t}\iiint_{\mathbb{R}^3\times\mathbb{R}^3\times\mathbb{R}_+}f\ln f\,\mathrm{d}I\mathrm{d}v\mathrm{d}x\leq0.
\end{align*}

\subsection{Notation}
We introduce the notation used throughout the paper.
\begin{itemize}    
    \item The macroscopic fields associated with $f$ are denoted by $\rho_f$, $U_f$, $\mathbf{\Theta}_f$, $T_{\mathrm{tr},f}$, $T_{\mathrm{int},f}$, $T_{\delta,f}$, $\tensortemptheta[f]$, and $T_{\theta,f}$. We omit the subscript $f$ or the argument $[f]$ when there is no risk of confusion. When $f$ carries a superscript, we retain the argument in the temperature tensor, as in $\tensortemptheta[f^n]$, and use the same superscript for the other macroscopic fields.

    \item On the vacuum set $\{\rho_f=0\}$, we set $\polygaussian[f]=0$.

    \item For scalars or vectors $a$ and $b$, we define
    \begin{align*}
    \begin{aligned}
        \langle a\rangle
        &:=(1+\vert a\vert^2)^{1/2},
        \qquad
        \langle a,b\rangle
        :=(1+\vert a\vert^2+\vert b\vert^2)^{1/2},
    \end{aligned}
    \end{align*}
    where $\vert\cdot\vert$ denotes the absolute value or the Euclidean norm, as appropriate.

    \item We define the weight
    \begin{alignat*}{2}
        \omega_\delta(x,v,I) 
        &:= 1+\vert x\vert^2+ \vert v\vert^2+2I^{2/\delta}, 
        &\qquad &(x,v,I)\in\mathbb{R}^3\times\mathbb{R}^3\times\mathbb{R}_+.
    \end{alignat*}

    \item For a function $h=h(x,v,I)$ on $\mathbb{R}^3\times\mathbb{R}^3\times\mathbb{R}_+$ and $r,q\geq0$, we define the global weighted norms by
    \begin{align*}   
    \begin{aligned}
        \vertiii{h}_{L^\infty_q}
        &:=\operatorname*{ess\,sup}_{(x,v,I)\in\mathbb{R}^3\times\mathbb{R}^3\times\mathbb{R}_+}
        \langle v,I^{1/\delta}\rangle^q
        \vert h(x,v,I)\vert,\\
        \vertiii{h}_{L^\infty_{r,q}}
        &:=\operatorname*{ess\,sup}_{(x,v,I)\in\mathbb{R}^3\times\mathbb{R}^3\times\mathbb{R}_+}
        \langle x\rangle^r\langle v,I^{1/\delta}\rangle^q
        \vert h(x,v,I)\vert,\\
        \vertiii{h}_{L^1_2}
        &:=\iiint_{\mathbb{R}^3\times\mathbb{R}^3\times\mathbb{R}_+}
        \langle v,I^{1/\delta}\rangle^2
        \vert h(x,v,I)\vert
        \,\mathrm{d}I\mathrm{d}v\mathrm{d}x.
    \end{aligned}
    \end{align*}
    For a function $g=g(v,I)$ on $\mathbb{R}^3\times\mathbb{R}_+$, we define the weighted norms in $(v,I)$ by 
    \begin{align*}
    \begin{aligned}
        \Vert g\Vert_{L^\infty_q}
        &:=\operatorname*{ess\,sup}_{(v,I)\in\mathbb{R}^3\times\mathbb{R}_+}
        \langle v,I^{1/\delta}\rangle^q
        \vert g(v,I)\vert,\\
        \Vert g\Vert_{L^1_2}
        &:=
        \iint_{\mathbb{R}^3\times\mathbb{R}_+}
        \langle v,I^{1/\delta}\rangle^2
        \vert g(v,I)\vert
        \,\mathrm{d}I\mathrm{d}v.
    \end{aligned}
    \end{align*}

    \item For a measurable set $A$, we denote its indicator function by $\mathds{1}_A$.

    \item We denote the $3\times3$ identity matrix by $\mathbf{I}$. For vectors $a,b\in\mathbb{R}^3$, the matrix $a\otimes b$ is defined by $(a\otimes b)_{ij}=a_i b_j$.

    \item For a matrix $\mathbf{A}=[A_{ij}]\in\mathbb{R}^{3\times3}$, we define its Frobenius norm by
    \begin{align*}
        \Vert\mathbf{A}\Vert_\mathrm{F}:=\left(\sum_{i,j=1}^3\vert A_{ij}\vert^2\right)^{1/2}.
    \end{align*}

    \item For matrices $\mathbf{A},\mathbf{B}\in\mathbb{R}^{3\times3}$, we define their Frobenius inner product by
    \begin{align*}
        \mathbf{A}:\mathbf{B}:=\operatorname{tr}(\mathbf{A}^\intercal\mathbf{B})=\sum_{i,j=1}^3 A_{ij}B_{ij},
    \end{align*}
    where $\mathbf{A}^\intercal$ denotes the transpose of $\mathbf{A}$. In particular, $\mathbf{A}:\mathbf{A}=\Vert\mathbf{A}\Vert_\mathrm{F}^2$.

    \item For symmetric matrices $\mathbf{A}$ and $\mathbf{B}$, we write $\mathbf{A}\leq\mathbf{B}$ if $\mathbf{B}-\mathbf{A}$ is positive semidefinite. We denote the largest and smallest eigenvalues of $\mathbf{A}$ by $\lambda_{\max}(\mathbf{A})$ and $\lambda_{\min}(\mathbf{A})$, respectively. If $\mathbf{A}$ is positive definite, we set $\lambda_{\max}^{p}(\mathbf{A}):=\bigl(\lambda_{\max}(\mathbf{A})\bigr)^p$ for $p>0$ and denote its symmetric positive definite square root by $\mathbf{A}^{1/2}$.

    \item Whenever $\mathbf{\Theta}_f$ is positive definite, we order its eigenvalues as
    \begin{align*}
    \begin{aligned}
        \lambda_1\geq\lambda_2\geq\lambda_3>0.
    \end{aligned}
    \end{align*}
    In particular,
    \begin{align*}
    \begin{aligned}
        \lambda_{\max}(\mathbf{\Theta}_f)
        &=\lambda_1,
        \qquad
        \lambda_{\min}(\mathbf{\Theta}_f)=\lambda_3,
        \qquad
        \det\mathbf{\Theta}_f=\lambda_1\lambda_2\lambda_3.
    \end{aligned}
    \end{align*}

    \item For a non-negative function $h=h(x,v,I)$, we define
    \begin{align*}
    \begin{aligned}
        \mathcal{H}[h]
        &:=
        \iiint_{\mathbb{R}^3\times\mathbb{R}^3\times\mathbb{R}_+}
        h\ln h
        \,\mathrm{d}I\mathrm{d}v\mathrm{d}x,
    \end{aligned}
    \end{align*}
    whenever the integral is well-defined. For a time-dependent function, we write $\mathcal{H}[h(t)]$. We use the conventions $0\ln0=0$ and $0\vert\ln0\vert=0$.

    \item The notation $C_{a,b,\cdots}$ denotes a positive constant depending on the indicated parameters, while $C$ denotes a generic positive constant. Constants may change from one occurrence to another.
\end{itemize}

\subsection{Main contributions and key ideas}
\paragraph{(1) \emph{Tail comparison estimates.}} In compactness arguments for BGK-type models, the main difficulty lies in identifying the limit of the Gaussian, which depends non-linearly on the distribution function. To treat this, the standard approach in the literature is to establish the weak convergence of $(1,v,|v|^2)f^\varepsilon$ in $L^1$ for a suitable family of approximate solutions $f^\varepsilon$ by using the Dunford--Pettis theorem. Then, the velocity averaging lemma yields the strong convergence of the macroscopic fields, which in turn allows us to identify the Gaussian limit. In the monatomic case, a key ingredient in deriving the equi-integrability and velocity tightness of $\{|v|^2f^{\varepsilon}\}_{\varepsilon}$ is the local third velocity moment estimate obtained in \cite{perthame1989global,park2016cauchy}. More precisely, for every compact set $K_x\subset\mathbb{R}^3$ and $T_*>0$, it holds that
\begin{align*}
    \begin{split}
        \sup_{0<\varepsilon\leq 1}\int^{T_*}_0\int_{K_x}\int_{\mathbb{R}^3}|v|^3f^{\varepsilon}(t,x,v)\, \mathrm{d}v\mathrm{d}x\mathrm{d}t\leq C_{K_x,T_*}.
    \end{split}
\end{align*}
This estimate relies on the observation that faster particles spend less time in the compact set $K_x$. In the polyatomic case, however, since the transport velocity is independent of $I$, the same argument yields only a mixed moment bound $|v|I^{2/\delta}$, providing no gain in the order of the internal energy moment. This is insufficient to control the internal energy tail. Furthermore, higher-order moments in the internal variable $I$ cannot be expected to be generated, even locally in space. To illustrate this, we consider the initial datum
\begin{align*}
    \begin{split}
        f_0(x,v,I)=\frac{e^{-|x|^2-|v|^2}}{(1+I)^{1+\frac{2}{\delta}}(\ln(e+I))^2}.
    \end{split}
\end{align*}
Clearly, $f_0$ has finite mass and total energy. However, for any $\eta>0$, we have
\begin{align*}
    \begin{split}
        \int^{T_*}_0\int_{K_x}\iint_{\mathbb{R}^3\times\mathbb{R}_+}I^{\frac{2}{\delta}+\eta}f(t,x,v,I) \, \mathrm{d}I\mathrm{d}v\mathrm{d}x\mathrm{d}t=\infty.
    \end{split}
\end{align*}
This observation motivates us to obtain the uniform vanishing of the energy tail directly, without relying on higher-order moment estimates.

To overcome this difficulty, we establish a direct comparison between the energy tails of the distribution function and its corresponding Gaussian. The key observation is that, whenever the local energy is sufficiently large, a certain fraction of this must be carried by the tail of the distribution function itself. More precisely, for an approximate solution $f^{\varepsilon}$, we introduce the local energy scale
\begin{align*}
    \begin{split}
        m^\varepsilon:=\frac{1}{\rho^\varepsilon}\iint_{\mathbb{R}^3\times\mathbb{R}_+}(1+|v|^2+2I^{2/\delta})f^{\varepsilon} \mathrm{d}I\mathrm{d}v.
    \end{split}
\end{align*}
For any $R\geq 1$, whenever $m^{\varepsilon}>R$, we have
\begin{align*}
    \begin{split} 
    \iint_{1+|x|^2+|v|^2+2I^{2/\delta}>R/2}(1+|v|^2+2I^{2/\delta})f^{\varepsilon} \mathrm{d}I\mathrm{d}v
    \geq \rho^\varepsilon m^\varepsilon-\frac{R}{2}\rho^\varepsilon
    \geq \frac{1}{2}\rho^\varepsilon m^\varepsilon.
    \end{split}
\end{align*}
In view of the cancellation property of the relaxation operator, the above observation allows us to control the energy tail of the Gaussian by that of $f^{\varepsilon}$. On the other hand, when $m^{\varepsilon}\leq R$, the fourth moment of the Gaussian provides sufficient decay of its energy tail in $(v,I)$. Combining these, we obtain the following tail comparison estimate (see Proposition~\ref{prop:tail-comparison}):
\begin{align*}
    \begin{split}
        &\iiint_{1+|x|^2+|v|^2+2I^{2/\delta}>R^2}(1+|v|^2+2I^{2/\delta})\mathcal{M}_{\nu,\theta}[f^\varepsilon] \, \mathrm{d}I\mathrm{d}v\mathrm{d}x\cr
        &\qquad\leq 2 \iiint_{1+|x|^2+|v|^2+2I^{2/\delta}>R/2}(1+|v|^2+2I^{2/\delta})f^{\varepsilon} \, \mathrm{d}I\mathrm{d}v\mathrm{d}x +\frac{C}{R}.
    \end{split}
\end{align*}
In addition to the energy tail comparison, we derive the following comparison estimate for the value tails:
\begin{align*}
    \begin{split}
        &\iiint_{\polygaussian[f^\varepsilon]>K^2}\mathcal{M}_{\nu,\theta}[f^\varepsilon] \,\mathrm{d}I\mathrm{d}v\mathrm{d}x\leq 2 \iiint_{f^{\varepsilon}>K/2}f^{\varepsilon}\,\mathrm{d}I\mathrm{d}v\mathrm{d}x+\frac{C}{K},\qquad K\geq 1.
    \end{split}
\end{align*}
This analysis is also based on the observation that, whenever the height of the Gaussian exceeds $K^2$ for sufficiently large $K$, a certain fraction of the local mass must be carried by the tail of $f^{\varepsilon}$.

A crucial feature of these two comparison estimates is that the thresholds on both sides tend to infinity simultaneously. Since the finiteness of the initial mass and total energy already guarantees the vanishing of both initial tails, we can propagate this property through the mild formulation without prescribing any rate of decay. Indeed, letting the thresholds tend to infinity in the resulting integral inequalities and applying Gronwall's inequality, we establish the uniform vanishing of both the value and energy tails of $f^\varepsilon$ and $\polygaussian[f^\varepsilon]$ on every finite time interval. The value tail estimate provides the equi-integrability of $f^\varepsilon$, which is traditionally obtained under additional assumptions on the initial entropy and second spatial moment (see Lemma~\ref{lem:equi-integrability-new}). And the energy tail estimate ensures tightness in phase space (see Lemma~\ref{lem:equi-integrability-new}). Together, these estimates yield the equi-integrability and tightness of the $(1+|v|^2+2I^{2/\delta})f^{\varepsilon}$ required by the Dunford--Pettis theorem, thereby allowing us to establish the existence of global weak solutions.

\medskip

\paragraph{(2) \emph{Anisotropic moment estimates.}}
A key ingredient in establishing well-posedness for the BGK-type models in weighted $L^{\infty}$ spaces is the linear estimate for the Gaussian. In particular, we expect the following estimate for the polyatomic ES-BGK Gaussian: 
\begin{align*}
    \begin{split}
        \|\polygaussian[f]\|_{L^{\infty}_q}\leq C_{\mathcal{M}}\Vert f\Vert_{L^\infty_q},\qquad q>5+\delta.
    \end{split}
\end{align*}
This estimate provides the a priori control needed to propagate weighted bounds along the Picard iteration. To achieve this in our setting, we first observe the following polyatomic ellipsoidal Gaussian structure (see Lemma~\ref{lem:weighted-critical-esbgk-gaussian}):
\begin{align}    \label{eq:into Gaussian est}
    \begin{split}
        \|\polygaussian[f]\|_{L^{\infty}_q}\leq C_{\delta,q}\frac{\rho}{\sqrt{\det \tensortemptheta}T^{\delta/2}_\theta}\left(\left\langle U\right\rangle^q+\lambda_{\max}^{q/2}(\tensortemptheta)+T^{q/2}_{\theta} \right).    
    \end{split}
\end{align}
The denominator measures the volume associated with the translational and internal temperature scales, and the numerator contains the powers of these scales generated by the polynomial weight. Therefore, the main difficulty is to control the temperature powers together with this volume factor.

The comparison argument used in \cite{park2019cauchy} addresses this difficulty by comparing the temperature tensor $\tensortemptheta$ with the scalar temperatures:
\begin{align*}
    \begin{split}
        [\theta T_\delta+(1-\theta)c_\nu T_{\mathrm{tr}}]\mathbf{I}\leq \tensortemptheta\leq C_\delta T_{\delta}\mathbf{I},\qquad c_{\nu}:=\min\{1-\nu,1+2\nu\}.
    \end{split}
\end{align*}
Together with 
\begin{align*}
    \begin{split}
        T_\theta=\theta T_{\delta}+(1-\theta)T_{\mathrm{int}},\qquad \lambda_{\max}(\tensortemptheta),T_{\theta}\leq C_\delta T_{\delta},
    \end{split}
\end{align*}
this reduces the weighted Gaussian estimate to expressions involving only the density, bulk velocity, and scalar temperatures as follows:
\refstepcounter{equation}\label{AAA}
\begin{align*}
    \begin{split}
        \|\polygaussian[f]\|_{L^{\infty}_q}&\leq C_{\delta,q}\frac{T^{(3+\delta)/2}_{\delta}}{[\theta T_{\delta}+(1-\theta)c_{\nu}T_{\mathrm{tr}}]^{3/2}[\theta T_{\delta}+(1-\theta)T_{\mathrm{int}}]^{\delta/2}}\cr
        &\qquad\times\underbrace{\left(\frac{\rho}{T^{(3+\delta)/2}_\delta}+\frac{\rho |U|^q}{T^{(3+\delta)/2}_{\delta}}+\rho T^{(q-3-\delta)/2}_{\delta} \right)}_{(\textup{\theequation})}.
    \end{split}
\end{align*}
The three terms in \eqref{AAA} can be controlled by \ref{item:M1}--\ref{item:M3} in Lemma~\ref{prop:four-moment-estimates}. However, estimating the anisotropic temperature tensor $\tensortemptheta$ through isotropic temperature matrices $T_{\mathrm{tr}}\mathbf{I}$ and $T_{\delta}\mathbf{I}$ introduces comparison coefficients that depend on $\nu$ and $\theta$, which govern the anisotropic structure of the tensor. In this process, the main obstruction arises at the critical pair $(\nu,\theta)=(-1/2,0)$, which satisfies
\begin{align*}
    \begin{split}
        \theta T_{\delta}+(1-\theta)c_\nu T_{\mathrm{tr}}=0.
    \end{split}
\end{align*}
At this pair, although the temperature tensor $\tensortemptheta$ remains positive definite, its scalar lower bound vanishes. Consequently, the preceding reduction no longer yields a finite weighted Gaussian bound, despite the availability of \ref{item:M1}--\ref{item:M3} in Lemma~\ref{prop:four-moment-estimates}. 

To avoid this degeneration, we retain the determinant and the internal temperature in the Gaussian estimate and establish the comparisons
\begin{align*}
    \begin{split}
        \det(\tensortemptheta) T^{\delta}_\theta\geq \det(\mathbf{\Theta})T^{\delta}_{\mathrm{int}},\qquad \lambda_{\max}(\tensortemptheta),T_{\theta}\leq \max\{\lambda_{\max}(\mathbf{\Theta}),T_{\mathrm{int}} \}.
    \end{split}
\end{align*}
Applying this to \eqref{eq:into Gaussian est}, we get
\begin{align*}
    \begin{split}
        \|\polygaussian[f]\|_{L^{\infty}_q}\leq C_{\delta,q}\left(\frac{\rho}{\sqrt{\det\mathbf{\Theta}}T^{\delta/2}_{\mathrm{int}}}+\frac{\rho|U|^q}{\sqrt{\det\mathbf{\Theta}}T^{\delta/2}_{\mathrm{int}}}+\frac{\rho(\lambda_{\max}^{q/2}(\mathbf{\Theta})+T^{q/2}_{\mathrm{int}})}{\sqrt{\det\mathbf{\Theta}}T^{\delta/2}_{\mathrm{int}}} \right).
    \end{split}
\end{align*}
To control the last term on the right-hand side of this new estimate, we establish the moment estimate \ref{item:M4}, which refines the imbalance of the thermal scale by anisotropy:
\begin{align*}
    \begin{split}
        \frac{\rho(\lambda_{\max}^{q/2}(\mathbf{\Theta})+T^{q/2}_{\mathrm{int}})}{\sqrt{\det\mathbf{\Theta}}T^{\delta/2}_{\mathrm{int}}}\leq C_{\delta,q}\Vert f\Vert_{L^\infty_q},\qquad q>5+\delta.       
    \end{split}
\end{align*}
The main idea to prove \ref{item:M4} relies on a decomposition adapted to the principal directions of $\mathbf{\Theta}$ to relate the longitudinal and energy moments to the volumes of the corresponding transverse sections. This allows us to control the temperature powers relative to the anisotropic volume factor by $\Vert f\Vert_{L^\infty_q}$ (see Lemma~\ref{prop:four-moment-estimates}). Consequently, \ref{item:M1}, \ref{item:M3}, and \ref{item:M4} in Lemma~\ref{prop:four-moment-estimates} together yield the desired estimate
\begin{align*}
    \begin{split}
        \|\polygaussian[f]\|_{L^{\infty}_q}\leq C_{\delta,q}\Vert f\Vert_{L^\infty_q},\qquad q>5+\delta,
    \end{split}
\end{align*}
uniformly over the full admissible range of $\nu\in[-1/2,1)$ and $\theta\in[0,1]$.

\subsection{Main results}

We now present our main results on global weak solutions and mild solutions to \eqref{eq:ES-BGK-eq}. Throughout this subsection, we fix $\delta>0$, $\nu\in[-1/2,1)$, and $\theta\in[0,1]$.

\begin{definition}    \label{def:polyatomic-weak}
Let $T_\ast>0$ and $f_0\in L^1(\mathbb{R}^3\times\mathbb{R}^3\times\mathbb{R}_+)$ be non-negative. We say that a non-negative function $f\in L^1((0,T_\ast)\times\mathbb{R}^3\times\mathbb{R}^3\times\mathbb{R}_+)$ is a weak solution of \eqref{eq:ES-BGK-eq} with initial datum $f_0$ if $\polygaussian[f]$ is well-defined for almost every $(t,x)$ and
\begin{align}    \label{eq:intro-weak-form}
    \begin{split}
        &-\iiint_{\mathbb{R}^3\times\mathbb{R}^3\times\mathbb{R}_+}
        f_0\varphi_0\,\mathrm{d}I\mathrm{d}v\mathrm{d}x
        -\int_0^{T_\ast}
        \iiint_{\mathbb{R}^3\times\mathbb{R}^3\times\mathbb{R}_+}
        f(\partial_t+v\cdot\nabla_x)\varphi
        \,\mathrm{d}I\mathrm{d}v\mathrm{d}x\mathrm{d}t\\
        &=\polyconst\int_0^{T_\ast}
        \iiint_{\mathbb{R}^3\times\mathbb{R}^3\times\mathbb{R}_+}
        (\polygaussian[f]-f)\varphi
        \,\mathrm{d}I\mathrm{d}v\mathrm{d}x\mathrm{d}t
    \end{split}
\end{align}
holds for every $\varphi\in\mathcal{C}_c^1([0,T_\ast)\times\mathbb{R}^3\times\mathbb{R}^3\times\mathbb{R}_+)$, where $\varphi_0=\varphi(0,\cdot,\cdot,\cdot)$. We call $f$ a global weak solution if the above holds for every $T_\ast>0$.
\end{definition}

Our first result establishes the existence of global weak solutions for initial data with finite mass and total energy.

\begin{theorem}    \label{thm:weak}
Suppose that $f_0\geq0$ satisfies
\begin{align}    \label{eq:intro-weak-data}
    \iiint_{\mathbb{R}^3\times\mathbb{R}^3\times\mathbb{R}_+}
    (1+\vert v\vert^2+2I^{2/\delta})f_0
    \,\mathrm{d}I\mathrm{d}v\mathrm{d}x<\infty.
\end{align}
Then \eqref{eq:ES-BGK-eq} admits a non-negative global weak solution
\begin{align*}
    f\in\mathcal{C}\bigl([0,\infty);L^1_2(\mathbb{R}^3\times\mathbb{R}^3\times\mathbb{R}_+)\bigr)
\end{align*}
with initial datum $f_0$. Moreover, $f$ satisfies the conservation laws
\begin{align}    \label{eq:endpoint-conservation-laws}
    \iiint_{\mathbb{R}^3\times\mathbb{R}^3\times\mathbb{R}_+}
    \begin{pmatrix}
        1\\
        v\\
        \frac12\vert v\vert^2+I^{2/\delta}
    \end{pmatrix}
    (f(t)-f_0)\,\mathrm{d}I\mathrm{d}v\mathrm{d}x=0
\end{align}
for every $t\geq0$.

Furthermore, if $f_0$ satisfies additionally
\begin{align}    \label{eq:intro-weak-entropy-data}
    \iiint_{\mathbb{R}^3\times\mathbb{R}^3\times\mathbb{R}_+}
    \bigl(\vert x\vert^2+\vert\ln f_0\vert\bigr)f_0
    \,\mathrm{d}I\mathrm{d}v\mathrm{d}x<\infty,
\end{align}
then, for every $T_\ast>0$, we have
\begin{align}    \label{eq:weak-entropy-absolute}
    \sup_{0\leq t\leq T_\ast}
    \iiint_{\mathbb{R}^3\times\mathbb{R}^3\times\mathbb{R}_+}
    \bigl(\vert x\vert^2+\vert\ln f(t)\vert\bigr)f(t)
    \,\mathrm{d}I\mathrm{d}v\mathrm{d}x
    \leq C_{T_\ast},
\end{align}
and the entropy dissipation inequality
\begin{align}    \label{eq:endpoint-entropy-dissipation}
    \mathcal{H}[f(t)]\leq\mathcal{H}[f(s)]
\end{align}
holds for every $0\leq s\leq t<\infty$.
\end{theorem}

To prove Theorem~\ref{thm:weak}, we approximate $f_0$ and pass to the limit in the corresponding mild solutions, which we define through the integral formula along characteristics.

\begin{definition}    \label{def:polyatomic-mild}
Let $T_\ast>0$ and $f_0\in L^1_2(\mathbb{R}^3\times\mathbb{R}^3\times\mathbb{R}_+)$ be non-negative. We say that a non-negative function
\begin{align*}
    f\in\mathcal{C}\bigl([0,T_\ast];L^1_2(\mathbb{R}^3\times\mathbb{R}^3\times\mathbb{R}_+)\bigr)
\end{align*}
is a mild solution of \eqref{eq:ES-BGK-eq} with initial datum $f_0$ if
\begin{align}    \label{eq:intro-mild-form}
    \begin{split}
        f(t,x,v,I)
        &=e^{-\polyconst t}f_0(x-tv,v,I)\\
        &\quad+\polyconst\int_0^t e^{-\polyconst(t-s)}
        \polygaussian[f](s,x-(t-s)v,v,I)\,\mathrm{d}s
    \end{split}
\end{align}
holds in $L^1_2$ for every $t\in[0,T_\ast]$.
\end{definition}

Since the integral term in \eqref{eq:intro-mild-form} is non-negative, the density $\rho_f(t,x)$ is bounded below by $e^{-\polyconst t}$ times the density of the freely transported initial datum. This motivates the density assumption in the following theorem.

\begin{theorem}    \label{thm:endpoint-mild-solution}
Let $r>3$, $q>5+\delta$, and $T_\ast>0$. Assume that $f_0\geq0$ satisfies
\begin{align*}
    \vertiii{f_0}_{L^\infty_{r,q}}
    +\vertiii{f_0}_{L^\infty_{q+r}}
    +\vertiii{f_0}_{L^1_2}
    +\iiint_{\mathbb{R}^3\times\mathbb{R}^3\times\mathbb{R}_+}
    f_0\vert\ln f_0\vert\,\mathrm{d}I\mathrm{d}v\mathrm{d}x
    <\infty,
\end{align*}
and that there exists $\rho_0>0$ such that
\begin{align}    \label{eq:free-transport-nonvacuum-endpoint}
    \iint_{\mathbb{R}^3\times\mathbb{R}_+}
    f_0(x-tv,v,I)\,\mathrm{d}I\mathrm{d}v
    \geq\rho_0\langle x\rangle^{-r}
\end{align}
for every $t\in[0,T_\ast]$ and almost every $x\in\mathbb{R}^3$. Then \eqref{eq:ES-BGK-eq} admits a unique non-negative mild solution $f$ with initial datum $f_0$ within the class of mild solutions whose norms in $L^\infty_{r,q}$ and $L^\infty_{q+r}$ are bounded on $[0,T_\ast]$. More precisely, for every $t\in[0,T_\ast]$, we have
\begin{align}    \label{eq:endpoint-solution-Linfty-bound}
    \begin{split}
        \vertiii{f(t)}_{L^\infty_{q+r}}
        &\leq e^{C_1t}\vertiii{f_0}_{L^\infty_{q+r}},\\
        \vertiii{f(t)}_{L^\infty_{r,q}}
        &\leq C_2e^{C_3t}
        \left(
            \vertiii{f_0}_{L^\infty_{r,q}}
            +\vertiii{f_0}_{L^\infty_{q+r}}
        \right),
    \end{split}
\end{align}
where $C_1,C_2,C_3>0$ depend only on $\delta,q,r,T_\ast$, and $\polyconst$. Moreover, the macroscopic fields satisfy
\begin{align}    \label{eq:endpoint-solution-density-lower}
    \rho_f(t,x)\geq e^{-\polyconst T_\ast}\rho_0\langle x\rangle^{-r}
\end{align}
and
\begin{align}    \label{eq:endpoint-solution-ellipticity}
    \begin{gathered}
        \rho_f(t,x)+\vert U_f(t,x)\vert^2\leq c_u,\\
        c_l\mathbf{I}\leq\mathbf{\Theta}_f(t,x),\,
        \tensortemptheta[f](t,x)\leq c_u\mathbf{I},\\
        c_l\leq T_{\mathrm{tr},f}(t,x),\,
        T_{\mathrm{int},f}(t,x),\,
        T_{\delta,f}(t,x),\,
        T_{\theta,f}(t,x)\leq c_u
    \end{gathered}
\end{align}
for every $t\in[0,T_\ast]$ and almost every $x\in\mathbb{R}^3$, where $0<c_l\leq c_u$ depend only on $\delta,q,r,T_\ast,\polyconst,\rho_0$, $\vertiii{f_0}_{L^\infty_{r,q}}$, and $\vertiii{f_0}_{L^\infty_{q+r}}$.
Moreover, $f$ satisfies the conservation laws \eqref{eq:endpoint-conservation-laws} and the entropy dissipation inequality \eqref{eq:endpoint-entropy-dissipation} on $[0,T_\ast]$.
\end{theorem}

\begin{remark}
Theorems~\ref{thm:weak} and~\ref{thm:endpoint-mild-solution} also hold on the spatial torus $\mathbb{T}^3$, with the spatial weights omitted.
\end{remark}

\subsection{Literature review}
\label{subsec:literature-review}

We review the mathematical literature on BGK-type models, organized into three categories: (1) monatomic BGK models, (2) monatomic ES-BGK models, and (3) polyatomic ES-BGK models.

\medskip
\noindent\textbullet\ \textbf{Monatomic BGK.}
A pioneering contribution to the mathematical analysis of the BGK model was the construction of global weak solutions in \cite{perthame1989global}. Subsequent work addressed uniqueness in weighted $L^\infty$ spaces on the torus \cite{perthame1993weighted} and in the whole space \cite{mischler1996uniqueness}. The existence theory was further developed in $L^p$ spaces \cite{zhang2007lp} and for a model with external forces \cite{wei2013bgk}. In a weighted $L^\infty$ framework, the infinite-energy regime was considered in \cite{chen2016infinite}. In contrast to these existence and uniqueness results, ill-posedness in exponentially weighted spaces was studied for both spatially homogeneous and inhomogeneous problems in \cite{lee2026illposedness}. On the other hand, near a global Maxwellian, global existence and the asymptotic behavior of solutions were studied in \cite{bellouquid2003global, yun2010cauchy}. Beyond the small perturbation regime, the Cauchy problem was also investigated for large-amplitude initial data satisfying a small relative entropy condition in \cite{bae2026large}. In the near-vacuum regime, global existence and uniqueness were established in \cite{park2026nontrivial}. Boundary value problems have also been studied in slab domains. The stationary problem was studied in \cite{ukai1992stationary} and recently global renormalized solutions to the time-dependent problem were constructed for large data under inflow or Maxwell boundary conditions in \cite{choi2026global}. The analysis has also been extended to models incorporating external forces or additional interactions. These include the BGK equation with external forces \cite{bosi2009bgk, wei2012cauchy}, the Fokker--Planck--BGK equation \cite{zhang2008global}, and the Vlasov--Poisson--BGK system \cite{zhang2010cauchy, zhang2013global}. Another line of research concerns macroscopic limits of kinetic models. Hydrodynamic limits of BGK models were investigated in \cite{berthelin2005kinetic, saint2002modele, saint2002discrete, saint2003bgk}. The diffusion and fractional diffusion limits for related kinetic equations were studied in \cite{degond2000diffusion, goudon2001approximation, dolbeault2007non, mellet2010fractional, mellet2011fractional}. For numerical studies, we refer to \cite{cho2026convergence, mieussens2001, pieraccini2007implicit, russo2009semilagrangian, russo2012convergence} and the references therein.

\medskip

\noindent\textbullet\ \textbf{Monatomic ES-BGK.} The $H$-theorem for the ES-BGK model was established in \cite{andries2000gaussian,brull2008new} for $\nu\in[-1/2,1)$. Under a restriction on the anisotropy of the stress tensor, the same result was also established in \cite{takata2020entropic} for $\nu\in[-1,-1/2)$, a range corresponding to Prandtl numbers below the unconditional lower bound of $2/3$. Excluding the critical point $\nu=-1/2$, numerous results have been established for $\nu\in(-1/2,1)$. Global weak solutions were constructed in \cite{park2016cauchy}. The uniqueness of classical solutions was studied on the torus \cite{yun2015classical} and in the whole space for a class of initial data allowing infinite total energy \cite{chen2018smooth}. For small perturbations of a global Maxwellian, global existence and long-time behavior of classical solutions were studied in the periodic setting \cite{yun2015ellipsoidal} and in the whole space \cite{hwang2019ellipsoidal}. Under smallness assumptions on the relative entropy and macroscopic moment deviations, unique global mild solutions were obtained for initial data allowing large spatial oscillations \cite{duan2017global}. A Cercignani-type entropy production estimate was proved in \cite{yun2016entropy}. The stationary inflow problem in a slab was treated in \cite{bang2016stationary}.

As noted in \cite{tournier2008Prandtl,may2006_Prandtl}, the Prandtl number for a dilute monatomic gas is close to $2/3$. In the ES-BGK model, the relation $\mathrm{Pr}=(1-\nu)^{-1}$ identifies this value with the critical endpoint $\nu=-1/2$, giving the endpoint case particular physical relevance. Several works have addressed this endpoint case. Global weak solutions were constructed in \cite{son2022cauchy}. Local existence and uniqueness of mild solutions were established in \cite{son2025local}. In \cite{brull2024stationary}, the stationary solutions in a slab with mixed boundary conditions were obtained. The Cercignani-type entropy production estimate was sharpened and extended in \cite{kim2022entropy}. More recently, unique global mild solutions were constructed in \cite{jeong2026unique}. In that work, the authors used anisotropic moment estimates to bound the ellipsoidal Gaussian uniformly in $\nu$, an approach which is the main motivation for the present work. For numerical studies of the monatomic ES-BGK model, we refer to \cite{mieussens2004numerical,filbet2011asymptotic,gallis2011investigation,meng2013assessment,russo2018convergence,boscarino2026asymptotic} and the references therein.

\medskip 

\noindent\textbullet\ \textbf{Polyatomic ES-BGK.}
The polyatomic ES-BGK model studied in the present paper was introduced in \cite{andries2000gaussian} as an extension of the monatomic model to gases with internal degrees of freedom. The authors also proved the $H$-theorem for this model. An alternative derivation of the same model via entropy minimization was later given in \cite{BrullSchneider2009}. For $-1/2<\nu<1$ and $\theta>0$, the comparison with $T_\delta$ was used in \cite{park2019cauchy} to prove existence and uniqueness of mild solutions in weighted $L^\infty$ spaces on the torus. The whole-space result in \cite{son2023infinite} includes $\nu=-1/2$ for $\theta>0$ and allows initial data with infinite total energy. The Cauchy problem in weighted $L^p$ spaces was studied in \cite{son2024lp}. For $-1/2<\nu<1$ and $0\leq\theta\leq1$, global existence and uniqueness of classical solutions near a global Maxwellian on the torus were established in \cite{yun2019polyatomic}. For $-1/2<\nu<1$, lower bounds on the entropy production in terms of relative entropy were obtained in \cite{park2016entropy}. For $0\leq\nu<1$ and $0\leq\theta\leq1$, a decomposition of the entropy production into two non-negative terms yielded weak $L^1$ compactness of the associated polyatomic Gaussians \cite{park2018positive}. Note that there is no well-posedness theory which covers all admissible $(\nu,\theta)$ with the critical pair $(-1/2,0)$.

\section{Construction of the mild solution}    \label{sec:mild-solutions}

In this section, we prove Theorem~\ref{thm:endpoint-mild-solution}. We first establish a linear weighted $L^\infty$ bound and Lipschitz continuity in $L^1_2$ for the polyatomic Gaussian $\polygaussian$ under suitable assumptions. By retaining the anisotropic structure of the stress tensor $\mathbf{\Theta}$ and the internal temperature $T_{\mathrm{int}}$ in the moment estimates, we obtain both bounds uniformly in $\nu$ and $\theta$, including the critical pair $(\nu,\theta)=(-1/2,0)$. We then introduce a suitable solution space and construct a unique mild solution to \eqref{eq:ES-BGK-eq} on an arbitrary finite time interval $[0,T_\ast]$.

\subsection{Estimates for the polyatomic Gaussian}  \label{sec:moment-estimates}

Since the estimates in this subsection are obtained at fixed $(t,x)$, we suppress the dependence on $(t,x)$ and write $f(v,I)=f(t,x,v,I)$. Unless otherwise specified, all norms in this subsection are taken with respect to $(v,I)\in\mathbb{R}^3\times\mathbb{R}_+$.

\subsubsection{Ellipsoidal moment estimates}

We first verify that the polyatomic Gaussian $\polygaussian[f]$ is well-defined whenever $f$ has positive mass and finite energy.

\begin{lemma}    \label{lem:theta-positive-definite}
Let $f\in L^1_2(\mathbb{R}^3\times\mathbb{R}_+)$ satisfy $f\geq0$ and
\begin{align*}
    \rho
    :=
    \iint_{\mathbb{R}^3\times\mathbb{R}_+}
    f(v,I)\,\mathrm{d}I\mathrm{d}v>0.
\end{align*}
Then the following statements hold.
\begin{enumerate}
    \item The stress tensor $\mathbf{\Theta}$ is symmetric positive definite.
    \item The temperatures $T_{\mathrm{int}}$, $T_{\mathrm{tr}}$, $T_\delta$, and $T_\theta$ are strictly positive for every $\theta\in[0,1]$.
    \item The temperature tensor $\tensortemptheta$ is symmetric positive definite for every $\nu\in[-1/2,1)$ and $\theta\in[0,1]$.
\end{enumerate}
\end{lemma}

\begin{proof}
The stress tensor $\mathbf{\Theta}$ is symmetric by definition. For any $\xi\in\mathbb{R}^3\setminus\{0\}$, we have
\begin{align*}
    \rho\xi^\intercal\mathbf{\Theta}\xi
    =
    \iint_{\mathbb{R}^3\times\mathbb{R}_+}
    \bigl\vert(v-U)\cdot\xi\bigr\vert^2
    f(v,I)\,\mathrm{d}I\mathrm{d}v>0,
\end{align*}
since $\rho>0$ and the set $\{(v,I):(v-U)\cdot\xi=0\}$ has Lebesgue measure zero. Thus, $\mathbf{\Theta}$ is positive definite. Similarly, the fact that $I^{2/\delta}>0$ for almost every $I\in\mathbb{R}_+$ yields
\begin{align*}
    T_{\mathrm{int}}
    =
    \frac{2}{\delta\rho}
    \iint_{\mathbb{R}^3\times\mathbb{R}_+}
    I^{2/\delta}f(v,I)\,\mathrm{d}I\mathrm{d}v>0.
\end{align*}
Since $3T_{\mathrm{tr}}=\operatorname{tr}\mathbf{\Theta}>0$, the positivity of $T_\delta$ and $T_\theta$ follows from their definitions. Moreover, the strict inequalities $0<\mathbf{\Theta}<3T_{\mathrm{tr}}\mathbf{I}$ imply
\begin{align*}
    (1-\nu)T_{\mathrm{tr}}\mathbf{I}+\nu\mathbf{\Theta}>0,
    \qquad -1/2\leq\nu<1.
\end{align*}
Together with the symmetry of $\mathbf{\Theta}$ and the positivity of $T_\delta$, this shows that $\tensortemptheta$ is symmetric positive definite for every $\theta\in[0,1]$.
\end{proof}

The following lemma provides velocity moment estimates originating in the work of Perthame and Pulvirenti \cite{perthame1993weighted}, adapted to the polyatomic ES-BGK setting. In particular, the final estimate \ref{item:M4} refines the thermal moment bound in \ref{item:M2} by retaining the determinant of the stress tensor and the internal temperature separately. This refinement resolves the imbalance in thermal scales arising from anisotropy and provides the control needed to establish the weighted Gaussian bound for all admissible $(\nu,\theta)$.

\begin{lemma}    \label{prop:four-moment-estimates}
Let $f\in L^1_2(\mathbb{R}^3\times\mathbb{R}_+)$ be non-negative with $\rho>0$, and let $\lambda_1\geq\lambda_2\geq\lambda_3>0$ be the eigenvalues of $\mathbf{\Theta}$. Then the following estimates hold.
\begin{enumerate}[label={\textup{[M\arabic*]}}, ref={\textup{[M\arabic*]}}, leftmargin=*, itemsep=1.1ex]
    \item    \label{item:M1} If $\Vert f\Vert_{L^\infty}<\infty$, then
    \begin{align*}
        \frac{\rho}
        {\sqrt{\det\mathbf{\Theta}}\,T_{\mathrm{int}}^{\delta/2}}
        \leq C_\delta\Vert f\Vert_{L^\infty}.
    \end{align*}
    \item    \label{item:M2} If $q>5+\delta$ and $\Vert f\Vert_{L^\infty_q}<\infty$, then
    \begin{align*}
        \rho\bigl(\vert U\vert^2+(3+\delta)T_\delta\bigr)^{(q-3-\delta)/2}
        \leq C_{\delta,q}\Vert f\Vert_{L^\infty_q}.
    \end{align*}
    \item    \label{item:M3} If $q>1$ and $\Vert f\Vert_{L^\infty_q}<\infty$, then
    \begin{align*}
        \frac{\rho\vert U\vert^{q+3+\delta}}
        {\sqrt{\det\mathbf{\Theta}}\,T_{\mathrm{int}}^{\delta/2}
        \bigl(\lambda_1+\vert U\vert^2\bigr)^{(3+\delta)/2}}
        \leq C_{\delta,q}\Vert f\Vert_{L^\infty_q}.
    \end{align*}
    \item    \label{item:M4} If $q>5+\delta$ and $\Vert f\Vert_{L^\infty_q}<\infty$, then
    \begin{align*}
        \frac{\rho\bigl(\lambda_1^{q/2}+T_{\mathrm{int}}^{q/2}\bigr)}
        {\sqrt{\det\mathbf{\Theta}}\,T_{\mathrm{int}}^{\delta/2}}
        \leq C_{\delta,q}\Vert f\Vert_{L^\infty_q}.
    \end{align*}
\end{enumerate}
\end{lemma}

\begin{proof}
Let $\{e_1,e_2,e_3\}$ be an orthonormal eigenbasis of $\mathbf{\Theta}$ with $\mathbf{\Theta}e_i=\lambda_i e_i$. By the definitions of $\mathbf{\Theta}$ and $T_{\mathrm{int}}$, we have, for $i=1,2,3$,
\begin{align}\label{eq:moment compute}
    \iint_{\mathbb{R}^3\times\mathbb{R}_+} \vert(v-U)\cdot e_i\vert^2 f(v,I)\,\mathrm{d}I\mathrm{d}v
    =\rho\lambda_i,
    \qquad
    \iint_{\mathbb{R}^3\times\mathbb{R}_+} I^{2/\delta}f(v,I)\,\mathrm{d}I\mathrm{d}v
    =\frac{\delta}{2}\rho T_{\mathrm{int}}.
\end{align}
Define
\begin{align*}
    Q(v,I)
    :=
    \sum_{i=1}^3
    \frac{\vert(v-U)\cdot e_i\vert^2}{\lambda_i}
    +\frac{I^{2/\delta}}{T_{\mathrm{int}}}
    =
    (v-U)^\intercal\mathbf{\Theta}^{-1}(v-U)
    +\frac{I^{2/\delta}}{T_{\mathrm{int}}}.
\end{align*}
Then, \eqref{eq:moment compute} gives
\begin{align}    \label{eq:ellipsoidal-q-moment}
    \iint_{\mathbb{R}^3\times\mathbb{R}_+}
    Q(v,I)f(v,I)\,\mathrm{d}I\mathrm{d}v
    =
    \left(3+\frac{\delta}{2}\right)\rho.
\end{align}
For $L>0$, we define
\begin{align*}
    E_L
    :=
    \bigl\{(v,I)\in\mathbb{R}^3\times\mathbb{R}_+:Q(v,I)\leq L^2\bigr\}.
\end{align*}
Under the change of variables
\begin{align*}
    y_i=\frac{(v-U)\cdot e_i}{\sqrt{\lambda_i}},
    \qquad
    z=\frac{I^{1/\delta}}{\sqrt{T_{\mathrm{int}}}},
\end{align*}
the volume of $E_L$ is given by
\begin{align}    \label{eq:ellipsoidal-volume}
    \begin{split}
        \vert E_L\vert
        =
        \delta\sqrt{\det\mathbf{\Theta}}\,T_{\mathrm{int}}^{\delta/2}
        \iint_{\substack{\vert y\vert^2+z^2\leq L^2\\z\geq0}}
        z^{\delta-1}\,\mathrm{d}z\mathrm{d}y
        =
        c_\delta\sqrt{\det\mathbf{\Theta}}\,T_{\mathrm{int}}^{\delta/2}
        L^{3+\delta},
    \end{split}
\end{align}
where $c_\delta>0$ depends only on $\delta$.

\medskip
\noindent$\bullet$ \textbf{Proof of \ref{item:M1}.}
Splitting the integral defining $\rho$ over $E_L$ and its complement, we obtain
\begin{align*}
    \begin{split}
        \rho
        &\leq
        \vert E_L\vert\Vert f\Vert_{L^\infty}
        +\frac{1}{L^2}
        \iint_{\mathbb{R}^3\times\mathbb{R}_+}
        Q(v,I)f(v,I)\,\mathrm{d}I\mathrm{d}v\\
        &=
        c_\delta\sqrt{\det\mathbf{\Theta}}\,T_{\mathrm{int}}^{\delta/2}
        L^{3+\delta}\Vert f\Vert_{L^\infty}
        +\frac{1}{L^2}\left(3+\frac{\delta}{2}\right)\rho,
    \end{split}
\end{align*}
where we used \eqref{eq:ellipsoidal-q-moment} and \eqref{eq:ellipsoidal-volume}. Choosing $L^2=6+\delta$ yields \ref{item:M1}.

\medskip
\noindent$\bullet$ \textbf{Proof of \ref{item:M2}.}
For $R>0$, splitting the integral over the regions $\vert v\vert^2+I^{2/\delta}\leq R^2$ and $\vert v\vert^2+I^{2/\delta}>R^2$, we have
\begin{align*}
    \begin{split}
        \rho\bigl(\vert U\vert^2+(3+\delta)T_\delta\bigr)
        &=
        \iint_{\mathbb{R}^3\times\mathbb{R}_+}
        (\vert v\vert^2+2I^{2/\delta})f(v,I)\,\mathrm{d}I\mathrm{d}v\\
        &\leq
        2\rho R^2
        +2\Vert f\Vert_{L^\infty_q}
        \iint_{\vert v\vert^2+I^{2/\delta}>R^2}
        (\vert v\vert^2+I^{2/\delta})^{(2-q)/2}
        \,\mathrm{d}I\mathrm{d}v\\
        &=
        2\rho R^2
        +C_{\delta,q}\Vert f\Vert_{L^\infty_q}R^{5+\delta-q},
    \end{split}
\end{align*}
where we used the substitution $z=I^{1/\delta}$ followed by polar coordinates in $(v,z)$ and the assumption $q>5+\delta$. Choosing
\begin{align*}
    R=
    \left(
        \frac{\Vert f\Vert_{L^\infty_q}}{\rho}
    \right)^{1/(q-3-\delta)},
\end{align*}
we obtain
\begin{align*}
    \vert U\vert^2+(3+\delta)T_\delta
    \leq C_{\delta,q}
    \left(
        \frac{\Vert f\Vert_{L^\infty_q}}{\rho}
    \right)^{2/(q-3-\delta)},
\end{align*}
which proves \ref{item:M2}.

\medskip
\noindent$\bullet$ \textbf{Proof of \ref{item:M3}.}
We may assume that $U\neq0$. On $E_L$, H\"older's inequality and \eqref{eq:ellipsoidal-volume} give
\begin{align*}
    \begin{split}
        \iint_{E_L}\vert v\vert f(v,I)\,\mathrm{d}I\mathrm{d}v
        &\leq
        \rho^{1-1/q}
        \left(
            \iint_{E_L}\vert v\vert^qf(v,I)\,\mathrm{d}I\mathrm{d}v
        \right)^{1/q}\\
        &\leq
        \rho^{1-1/q}
        \bigl(\Vert f\Vert_{L^\infty_q}\vert E_L\vert\bigr)^{1/q}\\
        &\leq
        C_{\delta,q}\rho^{1-1/q}
        \left(
            \Vert f\Vert_{L^\infty_q}
            \sqrt{\det\mathbf{\Theta}}\,T_{\mathrm{int}}^{\delta/2}
        \right)^{1/q}L^{(3+\delta)/q}.
    \end{split}
\end{align*}
On $E_L^c$, the Cauchy--Schwarz inequality and \eqref{eq:ellipsoidal-q-moment} yield
\begin{align*}
    \begin{split}
        \iint_{E_L^c}\vert v\vert f(v,I)\,\mathrm{d}I\mathrm{d}v
        &\leq
        \frac{1}{L}
        \left(
            \iint_{\mathbb{R}^3\times\mathbb{R}_+}
            Q(v,I)f(v,I)\,\mathrm{d}I\mathrm{d}v
        \right)^{1/2}
        \left(
            \iint_{\mathbb{R}^3\times\mathbb{R}_+}
            \vert v\vert^2f(v,I)\,\mathrm{d}I\mathrm{d}v
        \right)^{1/2}\\
        &\leq
        \frac{C_\delta\rho}{L}
        (\lambda_1+\vert U\vert^2)^{1/2},
    \end{split}
\end{align*}
where we used $\operatorname{tr}\mathbf{\Theta}\leq3\lambda_1$. Combining the above estimates with
\begin{align*}
    \rho\vert U\vert
    \leq
    \iint_{\mathbb{R}^3\times\mathbb{R}_+}
    \vert v\vert f(v,I)\,\mathrm{d}I\mathrm{d}v
\end{align*}
and choosing
\begin{align*}
    L=\frac{2C_\delta(\lambda_1+\vert U\vert^2)^{1/2}}{\vert U\vert},
\end{align*}
we obtain
\begin{align*}
    \frac{\rho\vert U\vert}{2}
    \leq
    C_{\delta,q}\rho^{1-1/q}
    \left(
        \Vert f\Vert_{L^\infty_q}
        \sqrt{\det\mathbf{\Theta}}\,T_{\mathrm{int}}^{\delta/2}
    \right)^{1/q}L^{(3+\delta)/q}.
\end{align*}
Rearranging the above inequality yields \ref{item:M3}.

\medskip
\noindent$\bullet$ \textbf{Proof of \ref{item:M4}.}
We first estimate the second moment in the longest principal direction $e_1$. By \eqref{eq:moment compute}, we have
\begin{align*}
    \iint_{\mathbb{R}^3\times\mathbb{R}_+}
    \vert v\cdot e_1\vert^2f(v,I)\,\mathrm{d}I\mathrm{d}v
    =\rho\lambda_1+\rho\vert U\cdot e_1\vert^2
    \geq\rho\lambda_1.
\end{align*}
Consequently,
\begin{align}    \label{eq:M4 claim}
    \iint_{\{\vert v\cdot e_1\vert\geq\sqrt{\lambda_1}/2\}}
    \vert v\cdot e_1\vert^2f(v,I)\,\mathrm{d}I\mathrm{d}v
    \geq\frac{3}{4}\rho\lambda_1.
\end{align}
Define
\begin{align*}
    Q_\perp(v,I)
    :=
    \frac{\vert(v-U)\cdot e_2\vert^2}{\lambda_2}
    +\frac{\vert(v-U)\cdot e_3\vert^2}{\lambda_3}
    +\frac{I^{2/\delta}}{T_{\mathrm{int}}},
\end{align*}
which satisfies
\begin{align*}
    \iint_{\mathbb{R}^3\times\mathbb{R}_+}
    Q_\perp(v,I)f(v,I)\,\mathrm{d}I\mathrm{d}v
    =\left(2+\frac{\delta}{2}\right)\rho.
\end{align*}
For $K_1>0$, we divide the region of integration in \eqref{eq:M4 claim} into
\begin{align*}
    \begin{split}
        \mathcal{D}_1
        &:=
        \bigl\{\vert v\cdot e_1\vert\geq\sqrt{\lambda_1}/2\bigr\}
        \cap\bigl\{Q_\perp(v,I)\leq K_1\vert v\cdot e_1\vert^2\bigr\},\\
        \mathcal{D}_2
        &:=
        \bigl\{\vert v\cdot e_1\vert\geq\sqrt{\lambda_1}/2\bigr\}
        \cap\bigl\{Q_\perp(v,I)>K_1\vert v\cdot e_1\vert^2\bigr\}.
    \end{split}
\end{align*}
Writing $v=se_1+v_2e_2+v_3e_3$, we observe that, for each fixed $s$, the transverse region defined by $Q_\perp(v,I)\leq K_1s^2$ has volume
\begin{align*}
    \begin{split}
        \operatorname{Vol}(s)
        &:=
        \iiint_{\{Q_\perp(v,I)\leq K_1s^2\}}
        \mathrm{d}v_2\mathrm{d}v_3\mathrm{d}I\\
        &=
        \pi\sqrt{\lambda_2\lambda_3}
        \int_0^{(T_{\mathrm{int}}K_1s^2)^{\delta/2}}
        \left(K_1s^2-\frac{I^{2/\delta}}{T_{\mathrm{int}}}\right)
        \,\mathrm{d}I\\
        &=
        \frac{2\pi}{2+\delta}
        \sqrt{\lambda_2\lambda_3}\,T_{\mathrm{int}}^{\delta/2}
        K_1^{(2+\delta)/2}\vert s\vert^{2+\delta}.
    \end{split}
\end{align*}
Here the second equality follows by computing the area of the ellipse in the $(v_2,v_3)$-plane for each fixed $I$. Since $\langle v,I^{1/\delta}\rangle\geq\vert s\vert$ and $q>5+\delta$, we obtain
\begin{align}    \label{eq:M4 D1 est}
    \begin{split}
        \iint_{\mathcal{D}_1}
        \vert v\cdot e_1\vert^2f(v,I)\,\mathrm{d}I\mathrm{d}v
        &\leq
        \Vert f\Vert_{L^\infty_q}
        \int_{\vert s\vert\geq\sqrt{\lambda_1}/2}
        \vert s\vert^{2-q}\operatorname{Vol}(s)\,\mathrm{d}s\\
        &\leq
        C_{\delta,q}\Vert f\Vert_{L^\infty_q}
        \sqrt{\lambda_2\lambda_3}\,T_{\mathrm{int}}^{\delta/2}
        K_1^{(2+\delta)/2}\lambda_1^{(5+\delta-q)/2}.
    \end{split}
\end{align}
On the other hand, we have
\begin{align}    \label{eq:M4 D2 est}
    \begin{split}
        \iint_{\mathcal{D}_2}
        \vert v\cdot e_1\vert^2f(v,I)\,\mathrm{d}I\mathrm{d}v
        \leq
        \frac{1}{K_1}
        \iint_{\mathbb{R}^3\times\mathbb{R}_+}
        Q_\perp(v,I)f(v,I)\,\mathrm{d}I\mathrm{d}v
        =\frac{2+\delta/2}{K_1}\rho.
    \end{split}
\end{align}
Inserting \eqref{eq:M4 D1 est} and \eqref{eq:M4 D2 est} into \eqref{eq:M4 claim} and choosing $K_1=4(2+\delta/2)/\lambda_1$, we obtain
\begin{align*}
    \rho\lambda_1
    \leq C_{\delta,q}\Vert f\Vert_{L^\infty_q}
    \sqrt{\lambda_2\lambda_3}\,T_{\mathrm{int}}^{\delta/2}
    \lambda_1^{(3-q)/2}.
\end{align*}
Since $\det\mathbf{\Theta}=\lambda_1\lambda_2\lambda_3$, this yields
\begin{align}    \label{eq:M4-1}
    \frac{\rho\lambda_1^{q/2}}
    {\sqrt{\det\mathbf{\Theta}}\,T_{\mathrm{int}}^{\delta/2}}
    \leq C_{\delta,q}\Vert f\Vert_{L^\infty_q}.
\end{align}

\medskip
We next estimate the term involving $T_{\mathrm{int}}$ by a similar argument. It follows from \eqref{eq:moment compute} that
\begin{align}    \label{eq:M4 claim 2}
    \iint_{\{I^{2/\delta}\geq\delta T_{\mathrm{int}}/4\}}
    I^{2/\delta}f(v,I)\,\mathrm{d}I\mathrm{d}v
    \geq\frac{\delta}{4}\rho T_{\mathrm{int}}.
\end{align}
Define
\begin{align*}
    Q_{\mathrm{tr}}(v)
    :=
    (v-U)^\intercal\mathbf{\Theta}^{-1}(v-U)
    =
    \sum_{i=1}^3
    \frac{\vert(v-U)\cdot e_i\vert^2}{\lambda_i},
\end{align*}
which satisfies
\begin{align*}
    \iint_{\mathbb{R}^3\times\mathbb{R}_+}
    Q_{\mathrm{tr}}(v)f(v,I)\,\mathrm{d}I\mathrm{d}v
    =3\rho.
\end{align*}
For $K_2>0$, we divide the region of integration in \eqref{eq:M4 claim 2} into
\begin{align*}
    \begin{split}
        \widetilde{\mathcal{D}}_1
        &:=
        \bigl\{I^{2/\delta}\geq\delta T_{\mathrm{int}}/4\bigr\}
        \cap\bigl\{Q_{\mathrm{tr}}(v)\leq K_2I^{2/\delta}\bigr\},\\
        \widetilde{\mathcal{D}}_2
        &:=
        \bigl\{I^{2/\delta}\geq\delta T_{\mathrm{int}}/4\bigr\}
        \cap\bigl\{Q_{\mathrm{tr}}(v)>K_2I^{2/\delta}\bigr\}.
    \end{split}
\end{align*}
For each fixed $I>0$, the velocity region defined by $Q_{\mathrm{tr}}(v)\leq K_2I^{2/\delta}$ is an ellipsoid centered at $U$ with volume
\begin{align*}
    \frac{4\pi}{3}\sqrt{\det\mathbf{\Theta}}\,K_2^{3/2}I^{3/\delta}.
\end{align*}
Thus, using $f(v,I)\leq\Vert f\Vert_{L^\infty_q}I^{-q/\delta}$ and $q>5+\delta$, we obtain
\begin{align}    \label{eq:M4 tilde D1 est}
    \begin{split}
        \iint_{\widetilde{\mathcal{D}}_1}
        I^{2/\delta}f(v,I)\,\mathrm{d}I\mathrm{d}v
        &\leq
        \frac{4\pi}{3}\Vert f\Vert_{L^\infty_q}
        \sqrt{\det\mathbf{\Theta}}\,K_2^{3/2}
        \int_{(\delta T_{\mathrm{int}}/4)^{\delta/2}}^{\infty}
        I^{(5-q)/\delta}\,\mathrm{d}I\\
        &\leq
        C_{\delta,q}\Vert f\Vert_{L^\infty_q}
        \sqrt{\det\mathbf{\Theta}}\,K_2^{3/2}
        T_{\mathrm{int}}^{(5+\delta-q)/2}.
    \end{split}
\end{align}
On the other hand,
\begin{align}    \label{eq:M4 tilde D2 est}
    \iint_{\widetilde{\mathcal{D}}_2}
    I^{2/\delta}f(v,I)\,\mathrm{d}I\mathrm{d}v
    \leq
    \frac{1}{K_2}
    \iint_{\mathbb{R}^3\times\mathbb{R}_+}
    Q_{\mathrm{tr}}(v)f(v,I)\,\mathrm{d}I\mathrm{d}v
    =\frac{3\rho}{K_2}.
\end{align}
Choosing $K_2=24/(\delta T_{\mathrm{int}})$ and combining \eqref{eq:M4 claim 2} with \eqref{eq:M4 tilde D1 est} and \eqref{eq:M4 tilde D2 est}, we deduce
\begin{align*}
    \frac{\delta}{8}\rho T_{\mathrm{int}}
    \leq C_{\delta,q}\Vert f\Vert_{L^\infty_q}
    \sqrt{\det\mathbf{\Theta}}\,T_{\mathrm{int}}^{(2+\delta-q)/2}.
\end{align*}
Rearranging the above inequality yields
\begin{align}    \label{eq:M4-2}
    \frac{\rho T_{\mathrm{int}}^{q/2}}
    {\sqrt{\det\mathbf{\Theta}}\,T_{\mathrm{int}}^{\delta/2}}
    \leq C_{\delta,q}\Vert f\Vert_{L^\infty_q}.
\end{align}
Adding \eqref{eq:M4-1} and \eqref{eq:M4-2} proves \ref{item:M4}.
\end{proof}

\subsubsection{Linear estimate of the polyatomic Gaussian}

We first bound the weighted $L^\infty$ norm of $\polygaussian[f]$ in terms of the associated macroscopic fields.

\begin{lemma}    \label{lem:weighted-critical-esbgk-gaussian}
Let $f\in L^1_2(\mathbb{R}^3\times\mathbb{R}_+)$ be non-negative with $\rho>0$. Then, for every $q>0$, we have
\begin{align*}
    \bigl\Vert\polygaussian[f]\bigr\Vert_{L^\infty_q}
    \leq
    C_{\delta,q}
    \frac{\rho}
    {\sqrt{\det\tensortemptheta}\,T_\theta^{\delta/2}}
    \left(
        \langle U\rangle^q
        +\lambda_{\max}^{q/2}(\tensortemptheta)
        +T_\theta^{q/2}
    \right).
\end{align*}
\end{lemma}

\begin{proof}
By Lemma~\ref{lem:theta-positive-definite}, $\tensortemptheta$ is symmetric positive definite and $T_\theta>0$. Thus, under the change of variables
\begin{align*}
    v=U+\tensorhalftemptheta z,
    \qquad
    I^{1/\delta}=T_\theta^{1/2}w,
\end{align*}
we obtain
\begin{align}    \label{eq:scaled-gaussian-norm}
    \begin{split}
        \bigl\Vert\polygaussian[f]\bigr\Vert_{L^\infty_q}
        &=
        \frac{\rho\Lambda_\delta}
        {\sqrt{\det(2\pi\tensortemptheta)}\,T_\theta^{\delta/2}}
        \sup_{(z,w)\in\mathbb{R}^3\times\mathbb{R}_+}
        \bigl\langle U+\tensorhalftemptheta z,T_\theta^{1/2}w\bigr\rangle^q
        e^{-\vert z\vert^2/2-w^2}.
    \end{split}
\end{align}
Since $\vert\tensorhalftemptheta z\vert^2\leq\lambda_{\max}(\tensortemptheta)\vert z\vert^2$, the triangle inequality gives
\begin{align*}
    \bigl\langle U+\tensorhalftemptheta z,T_\theta^{1/2}w\bigr\rangle^q
    \leq C_q
    \left(
        \langle U\rangle^q
        +\lambda_{\max}^{q/2}(\tensortemptheta)\vert z\vert^q
        +T_\theta^{q/2}w^q
    \right).
\end{align*}
Inserting this into \eqref{eq:scaled-gaussian-norm} and using
\begin{align*}
    \sup_{(z,w)\in\mathbb{R}^3\times\mathbb{R}_+}
    (1+\vert z\vert^q+w^q)e^{-\vert z\vert^2/2-w^2}
    <\infty,
\end{align*}
we obtain the desired estimate.
\end{proof}

Combining the preceding lemma with the ellipsoidal moment estimates in Lemma~\ref{prop:four-moment-estimates}, we establish the following linear weighted $L^\infty$ estimate uniformly in both relaxation parameters.

\begin{proposition}    \label{prop:critical-ES-Maxwellian-PP-style}
Let $q>5+\delta$. Assume that $f\geq0$, $\Vert f\Vert_{L^\infty_q}<\infty$, and $\rho>0$. Then there exists a constant $C_{\mathcal{M}}>0$, depending only on $\delta$ and $q$, such that
\begin{align*}
    \bigl\Vert\polygaussian[f]\bigr\Vert_{L^\infty_q}
    \leq C_{\mathcal{M}}\Vert f\Vert_{L^\infty_q}
\end{align*}
for every $\nu\in[-1/2,1)$ and $\theta\in[0,1]$.
\end{proposition}
\begin{proof}
Let $\lambda_1\geq\lambda_2\geq\lambda_3>0$ be the eigenvalues of $\mathbf{\Theta}$. We first recall the following estimates:
\begin{align}    \label{eq:G L lemma claim 1}
    \begin{split}
        \det(\tensortemptheta)T_\theta^\delta
        \geq\det(\mathbf{\Theta})T_{\mathrm{int}}^\delta,
        \qquad
        \lambda_{\max}(\tensortemptheta),\,T_\theta
        \leq\max\{\lambda_1,T_{\mathrm{int}}\}.
    \end{split}
\end{align}
The first inequality follows from the entropy comparison in \cite[Section~2]{park2016entropy} for $-1/2<\nu<1$ and $0<\theta\leq1$, and extends to $\nu=-1/2$ and $\theta=0$ by continuity. The remaining inequalities follow from the fact that $T_\theta$ and the eigenvalues of $\tensortemptheta$ are convex combinations of $\lambda_1$, $\lambda_2$, $\lambda_3$, and $T_{\mathrm{int}}$.
Applying Lemma~\ref{lem:weighted-critical-esbgk-gaussian} and \eqref{eq:G L lemma claim 1}, we obtain
\begin{align*}
    \begin{split}
        \bigl\Vert\polygaussian[f]\bigr\Vert_{L^\infty_q}
        &\leq
        C_{\delta,q}
        \frac{\rho}
        {\sqrt{\det\tensortemptheta}\,T_\theta^{\delta/2}}
        \left(
            \langle U\rangle^q
            +\lambda_{\max}^{q/2}(\tensortemptheta)
            +T_\theta^{q/2}
        \right)\\
        &\leq
        C_{\delta,q}
        \left(
            \frac{\rho}
            {\sqrt{\det\mathbf{\Theta}}\,T_{\mathrm{int}}^{\delta/2}}
            +
            \frac{\rho\vert U\vert^q}
            {\sqrt{\det\mathbf{\Theta}}\,T_{\mathrm{int}}^{\delta/2}}
            +
            \frac{\rho\bigl(\lambda_1^{q/2}+T_{\mathrm{int}}^{q/2}\bigr)}
            {\sqrt{\det\mathbf{\Theta}}\,T_{\mathrm{int}}^{\delta/2}}
        \right)\\
        &\equiv C_{\delta,q}(I_1+I_2+I_3).
    \end{split}
\end{align*}
By \ref{item:M1} and \ref{item:M4} in Lemma~\ref{prop:four-moment-estimates}, we have
\begin{align*}
    \begin{split}
        I_1+I_3
        &=
        \frac{\rho\bigl(1+\lambda_1^{q/2}+T_{\mathrm{int}}^{q/2}\bigr)}
        {\sqrt{\det\mathbf{\Theta}}\,T_{\mathrm{int}}^{\delta/2}}
        \leq C_\delta\Vert f\Vert_{L^\infty}
        +C_{\delta,q}\Vert f\Vert_{L^\infty_q}
        \leq C_{\delta,q}\Vert f\Vert_{L^\infty_q}.
    \end{split}
\end{align*}
For $I_2$, we consider two cases according to the relative sizes of $\vert U\vert$ and $\sqrt{\lambda_1}$. If $\vert U\vert\leq\sqrt{\lambda_1}$, then \ref{item:M4} gives
\begin{align*}
    \begin{split}
        I_2
        =
        \frac{\rho\vert U\vert^q}
        {\sqrt{\det\mathbf{\Theta}}\,T_{\mathrm{int}}^{\delta/2}}
        \leq
        \frac{\rho\lambda_1^{q/2}}
        {\sqrt{\det\mathbf{\Theta}}\,T_{\mathrm{int}}^{\delta/2}}
        \leq C_{\delta,q}\Vert f\Vert_{L^\infty_q}.
    \end{split}
\end{align*}
On the other hand, if $\vert U\vert>\sqrt{\lambda_1}$, then \ref{item:M3} yields
\begin{align*}
    \begin{split}
        I_2
        =
        \frac{\rho\vert U\vert^{q+3+\delta}}
        {\sqrt{\det\mathbf{\Theta}}\,T_{\mathrm{int}}^{\delta/2}
        \bigl(\lambda_1+\vert U\vert^2\bigr)^{(3+\delta)/2}}
        \left(
            \frac{\lambda_1+\vert U\vert^2}{\vert U\vert^2}
        \right)^{(3+\delta)/2}
        \leq
        2^{(3+\delta)/2}C_{\delta,q}\Vert f\Vert_{L^\infty_q}.
    \end{split}
\end{align*}
Collecting the estimates of $I_1$, $I_2$, and $I_3$, we conclude that
\begin{align*}
    \bigl\Vert\polygaussian[f]\bigr\Vert_{L^\infty_q}
    \leq C_{\mathcal{M}}\Vert f\Vert_{L^\infty_q},
\end{align*}
where $C_{\mathcal{M}}>0$ depends only on $\delta$ and $q$. This completes the proof.
\end{proof}

\subsubsection{Uniform ellipticity and Lipschitz continuity}    \label{sec:ellipticity-lipschitz}

We first establish bounds on the macroscopic fields and prove the uniform ellipticity of $\tensortemptheta$. These estimates will be used to prove the $L^1_2$-Lipschitz continuity of $\polygaussian$ with a constant independent of $\nu$ and $\theta$.

\begin{lemma}    \label{lem:endpoint-temperature-lower}
Let $q>5+\delta$. Suppose that $f\in L^1_2(\mathbb{R}^3\times\mathbb{R}_+)$ satisfies
\begin{align*}
    f\geq0,\qquad
    \Vert f\Vert_{L^\infty_q}<\infty,\qquad
    \rho\geq\rho_\ast>0.
\end{align*}
Then there exist constants $0<c_l\leq c_u$, depending only on $\delta$, $q$, $\rho_\ast$, and $\Vert f\Vert_{L^\infty_q}$, such that the following statements hold.
\begin{enumerate}
    \item    \label{item: density,velocity} The density, bulk velocity, and stress tensor satisfy
    \begin{align*}
        \rho+\vert U\vert^2+\operatorname{tr}\mathbf{\Theta}\leq c_u.
    \end{align*}
    \item    \label{item: stress,temp} The stress tensor and temperatures satisfy
    \begin{align*}
        c_l\mathbf{I}\leq\mathbf{\Theta}\leq c_u\mathbf{I},
        \qquad
        c_l\leq T_{\mathrm{tr}},T_{\mathrm{int}},T_\delta\leq c_u.
    \end{align*}
    \item    \label{item: relax_temp} For every $\nu\in[-1/2,1)$ and $\theta\in[0,1]$, the temperature tensor and relaxation temperature satisfy
    \begin{align*}
        c_l\mathbf{I}\leq\tensortemptheta\leq c_u\mathbf{I},
        \qquad
        c_l\leq T_\theta\leq c_u.
    \end{align*}
\end{enumerate}
\end{lemma}

\begin{proof}
Since $q>5+\delta$, we have
\begin{align*}
    \rho\left(1+\vert U\vert^2+\operatorname{tr}\mathbf{\Theta}
    +\frac{\delta}{2}T_{\mathrm{int}}\right)
    =\Vert f\Vert_{L^1_2}
    \leq C_{\delta,q}\Vert f\Vert_{L^\infty_q}.
\end{align*}
Together with $\rho\geq\rho_\ast$, this gives
$\rho+\vert U\vert^2+\operatorname{tr}\mathbf{\Theta}+T_{\mathrm{int}}\leq c_u$.
On the other hand, \ref{item:M1} in Lemma~\ref{prop:four-moment-estimates} yields
\begin{align}    \label{eq:ellipticity-determinant-lower}
    \lambda_1\lambda_2\lambda_3 T_{\mathrm{int}}^\delta
    \geq\left(\frac{\rho_\ast}{C_\delta\Vert f\Vert_{L^\infty_q}}\right)^2.
\end{align}
Since $\lambda_i,T_{\mathrm{int}}\leq c_u$, we have
\begin{align*}
    \lambda_1\lambda_2\lambda_3 T_{\mathrm{int}}^\delta
    \leq\min\{c_u^{2+\delta}\lambda_3,\,
    c_u^3T_{\mathrm{int}}^\delta\}.
\end{align*}
Together with \eqref{eq:ellipticity-determinant-lower}, this implies
\begin{align}    \label{eq:min eigen and Tint lower est}
    \min\{\lambda_3,T_{\mathrm{int}}\}\geq c_l>0.
\end{align}
Since all eigenvalues of $\mathbf{\Theta}$ belong to $[c_l,c_u]$, it follows that
\begin{align*}
    c_l\mathbf{I}\leq\mathbf{\Theta}\leq c_u\mathbf{I}.
\end{align*}
Moreover, $T_{\mathrm{tr}}$, $T_\delta$, $T_\theta$, and the eigenvalues of $\tensortemptheta$ are convex combinations of $\lambda_1$, $\lambda_2$, $\lambda_3$, and $T_{\mathrm{int}}$, and hence belong to $[c_l,c_u]$. This completes the proof.
\end{proof}

We next establish the Lipschitz continuity of the macroscopic fields with respect to the $L^1_2$ norm.

\begin{lemma}    \label{lem:macro-lipschitz-L12}
Let $q>5+\delta$. Suppose that $f,g\geq0$ satisfy
\begin{align*}
    f,g\in L^1_2(\mathbb{R}^3\times\mathbb{R}_+),
    \qquad
    \rho_f,\rho_g\geq\rho_\ast>0,
    \qquad
    \Vert f\Vert_{L^\infty_q}
    +\Vert g\Vert_{L^\infty_q}<\infty.
\end{align*}
Then
\begin{align}    \label{eq:basic-macroscopic-lipschitz}
    \begin{split}
        \vert\rho_f-\rho_g\vert+\vert U_f-U_g\vert
        +\Vert\mathbf{\Theta}_f-\mathbf{\Theta}_g\Vert_{\mathrm{F}}
        +\vert T_{\mathrm{int},f}-T_{\mathrm{int},g}\vert
        \leq C\Vert f-g\Vert_{L^1_2}.
    \end{split}
\end{align}
Consequently, for every $\nu\in[-1/2,1)$ and $\theta\in[0,1]$, we have
\begin{align*}
    \vert T_{\mathrm{tr},f}-T_{\mathrm{tr},g}\vert
    +\vert T_{\delta,f}-T_{\delta,g}\vert
    +\vert T_{\theta,f}-T_{\theta,g}\vert
    +\bigl\Vert\tensortemptheta[f]-\tensortemptheta[g]\bigr\Vert_{\mathrm{F}}
    \leq C\Vert f-g\Vert_{L^1_2},
\end{align*}
where $C$ depends only on $\delta$, $q$, $\rho_\ast$, and $\max\{\Vert f\Vert_{L^\infty_q},\Vert g\Vert_{L^\infty_q}\}$, and is independent of $\nu$ and $\theta$.
\end{lemma}

\begin{proof}
The definition of $\rho$ immediately gives
\begin{align*}
    \vert\rho_f-\rho_g\vert
    \leq\Vert f-g\Vert_{L^1_2}.
\end{align*}
For $\psi\in\{v_i,v_iv_j,I^{2/\delta}:1\leq i,j\leq3\}$, we have
\begin{align*}
    \begin{split}
        &\left\vert
        \frac{1}{\rho_f}
        \iint_{\mathbb{R}^3\times\mathbb{R}_+}
        \psi f\,\mathrm{d}I\mathrm{d}v
        -
        \frac{1}{\rho_g}
        \iint_{\mathbb{R}^3\times\mathbb{R}_+}
        \psi g\,\mathrm{d}I\mathrm{d}v
        \right\vert\\
        &\leq
        \frac{1}{\rho_f}
        \iint_{\mathbb{R}^3\times\mathbb{R}_+}
        \vert\psi\vert\vert f-g\vert\,\mathrm{d}I\mathrm{d}v
        +\frac{\vert\rho_f-\rho_g\vert}{\rho_f\rho_g}
        \iint_{\mathbb{R}^3\times\mathbb{R}_+}
        \vert\psi\vert g\,\mathrm{d}I\mathrm{d}v\\
        &\leq
        \frac{1}{\rho_\ast}\Vert f-g\Vert_{L^1_2}
        +\frac{\vert\rho_f-\rho_g\vert}{\rho_\ast^2}
        \Vert g\Vert_{L^1_2}\\
        &\leq C\Vert f-g\Vert_{L^1_2},
    \end{split}
\end{align*}
where we used $\vert\psi\vert\leq\langle v,I^{1/\delta}\rangle^2$ and $\Vert g\Vert_{L^1_2}\leq C_{\delta,q}\Vert g\Vert_{L^\infty_q}$ since $q>5+\delta$. This directly yields
\begin{align*}
    \vert U_f-U_g\vert
    +\vert T_{\mathrm{int},f}-T_{\mathrm{int},g}\vert
    \leq C\Vert f-g\Vert_{L^1_2}.
\end{align*}
Moreover, by Lemma~\ref{lem:endpoint-temperature-lower}, we have
\begin{align*}
    \begin{split}
        \Vert U_f\otimes U_f-U_g\otimes U_g\Vert_{\mathrm{F}}
        \leq
        (\vert U_f\vert+\vert U_g\vert)\vert U_f-U_g\vert
        \leq C\Vert f-g\Vert_{L^1_2}.
    \end{split}
\end{align*}
Combining this with the preceding estimate for $\psi=v_iv_j$ and the definition of $\mathbf{\Theta}$, we obtain \eqref{eq:basic-macroscopic-lipschitz}.
Finally, since
\begin{align*}
    \vert T_{\mathrm{tr},f}-T_{\mathrm{tr},g}\vert
    =\frac13\bigl\vert\operatorname{tr}
    (\mathbf{\Theta}_f-\mathbf{\Theta}_g)\bigr\vert
    \leq\frac{1}{\sqrt{3}}
    \Vert\mathbf{\Theta}_f-\mathbf{\Theta}_g\Vert_{\mathrm{F}},
\end{align*}
the remaining estimates follow from the definitions of $T_\delta$, $T_\theta$, and $\tensortemptheta$, together with the uniform boundedness of their coefficients for $\nu\in[-1/2,1)$ and $\theta\in[0,1]$. This completes the proof.
\end{proof}

We are now ready to establish the $L^1_2$-Lipschitz continuity of the polyatomic Gaussian $\polygaussian$.

\begin{proposition}    \label{prop:critical-maxwellian-L12-lipschitz}
Under the assumptions of Lemma~\ref{lem:macro-lipschitz-L12}, we have
\begin{align*}
    \bigl\Vert\polygaussian[f]-\polygaussian[g]\bigr\Vert_{L^1_2}
    \leq C_{\mathrm{Lip}}\Vert f-g\Vert_{L^1_2}
\end{align*}
for every $\nu\in[-1/2,1)$ and $\theta\in[0,1]$, where $C_{\mathrm{Lip}}$ depends only on $\delta$, $q$, $\rho_\ast$, and $\max\{\Vert f\Vert_{L^\infty_q},\allowbreak\Vert g\Vert_{L^\infty_q}\}$, and is independent of $\nu$ and $\theta$.
\end{proposition}

\begin{proof}
Fix $\nu\in[-1/2,1)$ and $\theta\in[0,1]$. For $\eta\in[0,1]$, we define
\begin{align*}
    \rho_\eta
    &:=
    \eta\rho_f+(1-\eta)\rho_g,
    &
    U_\eta
    &:=
    \eta U_f+(1-\eta)U_g,\\
    \tensoreta
    &:=
    \eta\tensortemptheta[f]+(1-\eta)\tensortemptheta[g],
    &
    T_{\theta,\eta}
    &:=
    \eta T_{\theta,f}+(1-\eta)T_{\theta,g}.
\end{align*}
By Lemma~\ref{lem:endpoint-temperature-lower}, there exist constants $c_l,c_u>0$, independent of $\eta,\nu,\theta$, such that
\begin{align}    \label{eq:interpolated-macroscopic-bounds}
    \rho_\ast\leq\rho_\eta\leq c_u,
    \qquad
    \vert U_\eta\vert^2\leq c_u,
    \qquad
    c_l\mathbf{I}\leq\tensoreta\leq c_u\mathbf{I},
    \qquad
    c_l\leq T_{\theta,\eta}\leq c_u.
\end{align}
We define the Gaussian $\mathcal{M}(\eta)$ corresponding to $(\rho_\eta,U_\eta,\tensoreta,T_{\theta,\eta})$ by
\begin{align*}
    \mathcal{M}(\eta)(v,I)
    :=
    \frac{\rho_\eta\Lambda_\delta}
    {\sqrt{\det(2\pi\tensoreta)}\,T_{\theta,\eta}^{\delta/2}}
    \exp\!\left(
        -\frac12(v-U_\eta)^\intercal\tensorinveta(v-U_\eta)
        -\frac{I^{2/\delta}}{T_{\theta,\eta}}
    \right).
\end{align*}
Applying the chain rule, we obtain
\begin{align}    \label{eq:eta-derivative-critical}
    \begin{split}
        \frac{\mathrm{d}}{\mathrm{d}\eta}\mathcal{M}(\eta)
        &=
        \frac{\mathcal{M}(\eta)}{\rho_\eta}(\rho_f-\rho_g)\\
        &\quad+
        \mathcal{M}(\eta)
        \bigl(\tensorinveta(v-U_\eta)\bigr)\cdot(U_f-U_g)\\
        &\quad+
        \frac12\mathcal{M}(\eta)
        \Bigl[
            \bigl(\tensorinveta(v-U_\eta)\bigr)
            \otimes
            \bigl(\tensorinveta(v-U_\eta)\bigr)
            -\tensorinveta
        \Bigr]
        :\bigl(\tensortemptheta[f]-\tensortemptheta[g]\bigr)\\
        &\quad+
        \mathcal{M}(\eta)
        \left(
            \frac{I^{2/\delta}}{T_{\theta,\eta}^2}
            -\frac{\delta}{2T_{\theta,\eta}}
        \right)
        (T_{\theta,f}-T_{\theta,g})\\
        &\equiv I_1+I_2+I_3+I_4.
    \end{split}
\end{align}
To estimate each term in \eqref{eq:eta-derivative-critical}, we introduce the change of variables
\begin{align}    \label{eq:c-o-v lipschitz}
    z:=\tensoreta^{-1/2}(v-U_\eta),
    \qquad
    w:=\frac{I^{1/\delta}}{\sqrt{T_{\theta,\eta}}}.
\end{align}
Then, we have
\begin{align*}
    \mathcal{M}(\eta)\,\mathrm{d}I\mathrm{d}v
    =
    \frac{\delta\rho_\eta\Lambda_\delta}{(2\pi)^{3/2}}
    e^{-\vert z\vert^2/2-w^2}w^{\delta-1}
    \,\mathrm{d}w\mathrm{d}z,
\end{align*}
and \eqref{eq:interpolated-macroscopic-bounds} gives
\begin{align*}
    1+\vert v\vert^2+I^{2/\delta}
    \leq C\bigl(1+\vert z\vert^2+w^2\bigr).
\end{align*}
Since $\delta>0$, all polynomial moments of $e^{-\vert z\vert^2/2-w^2}w^{\delta-1}$ are finite. In the following estimates, $C>0$ is independent of $\eta$, $\nu$, and $\theta$.

\medskip

We estimate only $I_3$ and $I_4$, since $I_1$ and $I_2$ can be treated similarly. Using $\Vert a\otimes a\Vert_{\mathrm{F}}=\vert a\vert^2$ and \eqref{eq:interpolated-macroscopic-bounds}, we have
\begin{align*}
    \begin{split}
        \Bigl\Vert
            \bigl(\tensorinveta(v-U_\eta)\bigr)
            \otimes
            \bigl(\tensorinveta(v-U_\eta)\bigr)
            -\tensorinveta
        \Bigr\Vert_{\mathrm{F}}
        &\leq
        \bigl\vert\tensorinveta(v-U_\eta)\bigr\vert^2
        +\Vert\tensorinveta\Vert_{\mathrm{F}}\\
        &\leq c_l^{-1}\vert z\vert^2+\sqrt{3}c_l^{-1}
        \leq C\bigl(1+\vert z\vert^2\bigr).
    \end{split}
\end{align*}
Therefore, applying the Cauchy--Schwarz inequality for the Frobenius inner product and \eqref{eq:c-o-v lipschitz}, we obtain
\begin{align}    \label{eq:gaussian-I3-L12}
    \begin{split}
        &\Vert I_3\Vert_{L^1_2}\\
        &\leq
        C\rho_\eta
        \bigl\Vert\tensortemptheta[f]-\tensortemptheta[g]\bigr\Vert_{\mathrm{F}}
        \iint_{\mathbb{R}^3\times\mathbb{R}_+}
        \bigl(1+\vert z\vert^2+w^2\bigr)
        \bigl(1+\vert z\vert^2\bigr)
        e^{-\vert z\vert^2/2-w^2}w^{\delta-1}
        \,\mathrm{d}w\mathrm{d}z\\
        &\leq
        C\rho_\eta
        \bigl\Vert\tensortemptheta[f]-\tensortemptheta[g]\bigr\Vert_{\mathrm{F}}.
    \end{split}
\end{align}
Finally, for $I_4$, we observe from \eqref{eq:interpolated-macroscopic-bounds} that
\begin{align*}
    \left\vert
        \frac{I^{2/\delta}}{T_{\theta,\eta}^2}
        -\frac{\delta}{2T_{\theta,\eta}}
    \right\vert
    =
    \frac{1}{T_{\theta,\eta}}
    \left\vert w^2-\frac{\delta}{2}\right\vert
    \leq
    \frac{1}{c_l}\left(w^2+\frac{\delta}{2}\right)
    \leq C(1+w^2).
\end{align*}
Together with \eqref{eq:c-o-v lipschitz}, this gives
\begin{align}    \label{eq:gaussian-I4-L12}
    \begin{split}
        &\Vert I_4\Vert_{L^1_2}\\
        &\leq
        C\rho_\eta\vert T_{\theta,f}-T_{\theta,g}\vert
        \iint_{\mathbb{R}^3\times\mathbb{R}_+}
        \bigl(1+\vert z\vert^2+w^2\bigr)(1+w^2)
        e^{-\vert z\vert^2/2-w^2}w^{\delta-1}
        \,\mathrm{d}w\mathrm{d}z\\
        &\leq C\rho_\eta\vert T_{\theta,f}-T_{\theta,g}\vert.
    \end{split}
\end{align}
Collecting the estimates for $I_1,\ldots,I_4$, we obtain
\begin{align*}
    \begin{split}
        \left\Vert
            \frac{\mathrm{d}}{\mathrm{d}\eta}\mathcal{M}(\eta)
        \right\Vert_{L^1_2}
        &\leq\sum_{j=1}^4\Vert I_j\Vert_{L^1_2}\\
        &\leq C\vert\rho_f-\rho_g\vert
        +C\rho_\eta\Bigl(
            \vert U_f-U_g\vert
            +\bigl\Vert\tensortemptheta[f]-\tensortemptheta[g]\bigr\Vert_{\mathrm{F}}
            +\vert T_{\theta,f}-T_{\theta,g}\vert
        \Bigr)\\
        &\leq C_{\mathrm{Lip}}\Vert f-g\Vert_{L^1_2},
    \end{split}
\end{align*}
where we used Lemma~\ref{lem:macro-lipschitz-L12} and $\rho_\eta\leq c_u$ in the last inequality. Since $\mathcal{M}(1)=\polygaussian[f]$ and $\mathcal{M}(0)=\polygaussian[g]$, we conclude that
\begin{align*}
    \begin{split}
        \bigl\Vert\polygaussian[f]-\polygaussian[g]\bigr\Vert_{L^1_2}
        =
        \left\Vert
            \int_0^1
            \frac{\mathrm{d}}{\mathrm{d}\eta}\mathcal{M}(\eta)
            \,\mathrm{d}\eta
        \right\Vert_{L^1_2}
        \leq
        \int_0^1
        \left\Vert
            \frac{\mathrm{d}}{\mathrm{d}\eta}\mathcal{M}(\eta)
        \right\Vert_{L^1_2}\,\mathrm{d}\eta
        \leq C_{\mathrm{Lip}}\Vert f-g\Vert_{L^1_2}.
    \end{split}
\end{align*}
This completes the proof.
\end{proof}

\subsection{Fixed-point setup}    \label{sec:endpoint-mild-solutions}

We are now ready to construct a mild solution to \eqref{eq:ES-BGK-eq} using the estimates established in the preceding subsection. Throughout this subsection, we fix $T_\ast>0$ and assume that $f_0$ satisfies the hypotheses of Theorem~\ref{thm:endpoint-mild-solution}. 

\begin{definition}\label{def:Sol space}
    For $T_\ast>0$, we define the solution space $\Omega$ with its metric $d$ as follows:
\begin{gather*}
    \Omega:=\left\{f\in\mathcal{C}\bigl([0,T_\ast];L^1_2(\mathbb{R}^3\times\mathbb{R}^3\times\mathbb{R}_+)\bigr):f\text{ satisfies \ref{condition: a1}--\ref{condition: a3}}\right\},\\
    d(f,g):=\sup_{0\leq t\leq T_\ast}\vertiii{f(t)-g(t)}_{L^1_2},
\end{gather*}
where \ref{condition: a1}--\ref{condition: a3} denote the following conditions, imposed for every $t\in[0,T_\ast]$:
\begin{enumerate}[label=\textup{[A\arabic*]}, ref=\textup{[A\arabic*]}, leftmargin=*, itemsep=1.1ex]
    \item \label{condition: a1} $f$ is non-negative for almost every $(x,v,I)$.

    \item \label{condition: a2} The weighted norms satisfy
    \begin{align*}
        \vertiii{f(t)}_{L^\infty_{q+r}} &\leq e^{C_1t}\vertiii{f_0}_{L^\infty_{q+r}},\\
        \vertiii{f(t)}_{L^\infty_{r,q}} &\leq C_2e^{C_3t}\bigl\{\vertiii{f_0}_{L^\infty_{q+r}}+\vertiii{f_0}_{L^\infty_{r,q}}\bigr\},
    \end{align*}
    where
    \begin{align*}
        C_1=\polyconst(C_{\mathcal{M}}-1),\qquad
        C_2=2^{r-1}(1+T_\ast)^r,\qquad
        C_3=\polyconst(2C_{\mathcal{M}}C_2-1).
    \end{align*}
    Here $C_{\mathcal{M}}>1$ is a common constant in Proposition~\ref{prop:critical-ES-Maxwellian-PP-style} for the exponents $q$ and $q+r$.

    \item \label{condition: a3} The macroscopic fields satisfy
    \begin{gather*}
        \rho(t,x)\geq e^{-\polyconst T_\ast}\rho_0\langle x\rangle^{-r},\\
        \rho(t,x)+\vert U(t,x)\vert^2\leq c_u,\\
        c_l\leq T_{\mathrm{tr}}(t,x),\,T_{\mathrm{int}}(t,x),\,T_\delta(t,x),\,T_\theta(t,x)\leq c_u,\\
        c_l\mathbf{I}\leq\mathbf{\Theta}(t,x),\,\tensortemptheta(t,x)\leq c_u\mathbf{I},
    \end{gather*}
    for almost every $x\in\mathbb{R}^3$. Here $0<c_l\leq c_u$ are fixed constants depending only on $\delta,q,r,T_\ast,\polyconst,\rho_0$, and $f_0$.
\end{enumerate}
\end{definition}

Our goal is to construct a sequence of iterates in $\Omega$ that is Cauchy with respect to $d$.

\begin{proof}[\textbf{Proof of Theorem~\ref{thm:endpoint-mild-solution}}]
We follow the standard iteration argument in \cite{jeong2026unique,mischler1996uniqueness,park2019cauchy,perthame1993weighted,son2023infinite,yun2015classical}. We define the sequence $\{f^n\}_{n\geq1}$ inductively by
\begin{align}    \label{eq:ESBGK picard eq}
    \left\{
    \begin{aligned}
        \partial_t f^{n+1}+v\cdot\nabla_x f^{n+1}
        &=\polyconst\bigl(\polygaussian[f^n]-f^{n+1}\bigr),\\
        \partial_t f^1+v\cdot\nabla_x f^1+\polyconst f^1
        &=0,\qquad f^1\vert_{t=0}=f_0,\\
        f^{n+1}\vert_{t=0}&=f_0.
    \end{aligned}
    \right.
    \qquad n\geq1.
\end{align}
The non-negativity of the polyatomic Gaussian and the linear weighted $L^\infty$ estimate in Proposition~\ref{prop:critical-ES-Maxwellian-PP-style} for the exponents $q$ and $q+r$ yield \ref{condition: a1} and \ref{condition: a2}, respectively. Moreover, using \ref{condition: a2} and the free-transport lower bound \eqref{eq:free-transport-nonvacuum-endpoint}, we apply Lemma~\ref{lem:endpoint-temperature-lower} to $\langle x\rangle^rf^n$ to obtain \ref{condition: a3}. It follows by induction that $f^n\in\Omega$ for every $n\geq1$.
Furthermore, applying Proposition~\ref{prop:critical-maxwellian-L12-lipschitz} with the same rescaling as above and using the homogeneity of $\polygaussian$, we obtain
\begin{align*}
    \vertiii{f^{n+1}(t)-f^n(t)}_{L^1_2}
    \leq
    \polyconst C_{\mathrm{Lip}}
    \int_0^t 
    \vertiii{f^n(s)-f^{n-1}(s)}_{L^1_2}
    \,\mathrm{d}s,
    \qquad n\geq2.
\end{align*}
Iterating this inequality, we deduce that $\{f^n\}_{n\geq1}$ is a Cauchy sequence with respect to $d$. Consequently, the sequence converges to a mild solution $f\in\Omega$, and uniqueness in the stated class follows from the same Lipschitz estimate and Gr\"onwall's inequality. The conservation laws and the entropy dissipation inequality follow by arguments analogous to those in \cite{andries2000gaussian,park2019cauchy,son2023infinite}. We omit the details.
\end{proof}

\section{Global weak solutions}    \label{sec:polyatomic-weak-solutions-new}
In this section, we prove Theorem~\ref{thm:weak} by constructing approximate mild solutions and passing to the limit through a compactness argument. Throughout this section, we assume that $f_0$ satisfies \eqref{eq:intro-weak-data} and recall the weight
\begin{align*}
    \omega_\delta(x,v,I):=1+|x|^2+\vert v\vert^2+2I^{2/\delta}.
\end{align*}

\subsection{Approximate solutions and tail comparison}
We first approximate $f_0$ by initial data satisfying the assumptions of Theorem~\ref{thm:endpoint-mild-solution}. We then establish two tail comparison estimates between the corresponding approximate solutions and their polyatomic Gaussians. Fix $r>3$ and $q>5+\delta$, and extend $f_0$ by zero to $I<0$. Let $\zeta\in\mathcal{C}_c^\infty(\mathbb{R}^7)$ be non-negative and satisfy
\begin{align*}
    \iiint_{\mathbb{R}^3\times\mathbb{R}^3\times\mathbb{R}}
    \zeta\,\mathrm{d}I\mathrm{d}v\mathrm{d}x=1,
    \qquad
    \operatorname{supp}\zeta
    \subset\bigl\{(x,v,I):|x|^2+\vert v\vert^2+I^2<1,\ I>0\bigr\}.
\end{align*}
Setting $\zeta_\varepsilon(x,v,I)=\varepsilon^{-7}\zeta(x/\varepsilon,v/\varepsilon,I/\varepsilon)$, we define
\begin{align}    \label{eq:step1-f0-new}
    f_0^\varepsilon
    =
    \zeta_\varepsilon*
    \left(
        f_0\mathds{1}_{\{|x|^2+\vert v\vert^2+|I|^{2/\delta}\leq\varepsilon^{-2}\}}
    \right)
    +\varepsilon\langle x\rangle^{-r}e^{-\vert v\vert^2-I^{2/\delta}},
    \qquad 0<\varepsilon\leq1,
\end{align}
which satisfies the assumptions of Theorem~\ref{thm:endpoint-mild-solution}. Moreover, the standard properties of truncation and mollification give
\begin{align}    \label{eq:step1-uniform-moment-new}
    \sup_{0<\varepsilon\leq1}
    \iiint_{\mathbb{R}^3\times\mathbb{R}^3\times\mathbb{R}_+}
    (1+\vert v\vert^2+2I^{2/\delta})f_0^\varepsilon
    \,\mathrm{d}I\mathrm{d}v\mathrm{d}x<\infty,
\end{align}
and
\begin{align*}
    f_0^\varepsilon\to f_0
    \quad\text{almost everywhere},
    \qquad
    \vertiii{f_0^\varepsilon-f_0}_{L^1_2}\to0,
    \qquad\text{as }\varepsilon\to0.
\end{align*}

Applying Theorem~\ref{thm:endpoint-mild-solution}, we obtain a non-negative global mild solution $f^\varepsilon$ satisfying
\begin{align}    \label{eq:step2-app-sol-new}
    \partial_t f^\varepsilon+v\cdot\nabla_x f^\varepsilon
    =\polyconst\bigl(\polygaussian[f^\varepsilon]-f^\varepsilon\bigr),
    \qquad
    f^\varepsilon\vert_{t=0}=f_0^\varepsilon.
\end{align}
Since $f^\varepsilon$ and $\polygaussian[f^\varepsilon]$ have the same local mass and total energy, for any $T_*>0$, the conservation laws \eqref{eq:endpoint-conservation-laws} and \eqref{eq:step1-uniform-moment-new} yield
\begin{align}    \label{eq:step2-f-eps-bdd-new}
    \begin{split}
        \sup_{0<\varepsilon\leq1}\sup_{0\leq t\leq T_*}
        \iiint_{\mathbb{R}^3\times\mathbb{R}^3\times\mathbb{R}_+}
        (1+\vert v\vert^2+2I^{2/\delta})
        \bigl(f^\varepsilon(t)+\polygaussian[f^\varepsilon](t)\bigr)
        \,\mathrm{d}I\mathrm{d}v\mathrm{d}x
        \leq C_{T_*},
    \end{split}
\end{align}
where $C_{T_*}$ is uniform in $\varepsilon$.

In the following proposition, we compare the value and energy tails of $\polygaussian[f^\varepsilon]$ with those of $f^\varepsilon$.

\begin{proposition}    \label{prop:tail-comparison}
Let $f^\varepsilon$ be the approximate mild solution of \eqref{eq:step2-app-sol-new}. Then, for every $0\leq t\leq T_*$ and for all $K\geq 1$ and $R\geq 1$, we have
\begin{align}    \label{eq:comparison-value-M-f}
    \begin{split}
        \iiint_{\{\polygaussian[f^\varepsilon](t)>K^2\}}
        \polygaussian[f^\varepsilon](t)
        \,\mathrm{d}I\mathrm{d}v\mathrm{d}x
        \leq
        2\iiint_{\{f^\varepsilon(t)>K/2\}}
        f^\varepsilon(t)
        \,\mathrm{d}I\mathrm{d}v\mathrm{d}x
        +\frac{C}{K},
    \end{split}
\end{align}
and
\begin{align}    \label{eq:comparison-M-f-new}
    \begin{split}
        &\iiint_{\{\omega_\delta>R^2\}}
        (1+\vert v\vert^2+2I^{2/\delta})
        \polygaussian[f^\varepsilon](t)
        \,\mathrm{d}I\mathrm{d}v\mathrm{d}x\\
        &\leq
        2\iiint_{\{\omega_\delta>R/2\}}
        (1+\vert v\vert^2+2I^{2/\delta})
        f^\varepsilon(t)
        \,\mathrm{d}I\mathrm{d}v\mathrm{d}x
        +\frac{C}{R},
    \end{split}
\end{align}
where $C>0$ is independent of $\varepsilon$, $T_*$, $K$, and $R$.
\end{proposition}

\begin{proof}
 Since both distributions vanish on the vacuum set, it suffices to consider $\rho^\varepsilon(x)>0$. Here the $L^\infty$ norm is taken with respect to $(v,I)$ at fixed $(t,x)$.

\medskip

\noindent$\bullet$ \textbf{Proof of \eqref{eq:comparison-value-M-f}.}
We introduce the auxiliary Gaussian
\begin{align*}
    \mathcal{G}_{f^\varepsilon}
    :=
    \frac{\rho^\varepsilon\Lambda_\delta}
    {\sqrt{\det(2\pi\mathbf{\Theta}^\varepsilon)}
    (T^\varepsilon_{\mathrm{int}})^{\delta/2}}
    \exp\left(
        -\frac12(v-U^\varepsilon)^\intercal
        (\mathbf{\Theta}^\varepsilon)^{-1}(v-U^\varepsilon)
        -\frac{I^{2/\delta}}{T^\varepsilon_{\mathrm{int}}}
    \right).
\end{align*}
Since $f^\varepsilon$ and $\mathcal{G}_{f^\varepsilon}$ have the same moments against $1$, $v$, $v\otimes v$, and $I^{2/\delta}$, it follows that
\begin{align*}
    \begin{split}
        \iint_{\mathbb{R}^3\times\mathbb{R}_+}
        f^\varepsilon
        \ln\left(
            \frac{\mathcal{G}_{f^\varepsilon}}
            {\Vert\mathcal{G}_{f^\varepsilon}\Vert_{L^\infty}}
        \right)\,\mathrm{d}I\mathrm{d}v
        =
        \iint_{\mathbb{R}^3\times\mathbb{R}_+}
        \mathcal{G}_{f^\varepsilon}
        \ln\left(
            \frac{\mathcal{G}_{f^\varepsilon}}
            {\Vert\mathcal{G}_{f^\varepsilon}\Vert_{L^\infty}}
        \right)\,\mathrm{d}I\mathrm{d}v
        =-\frac{3+\delta}{2}\rho^\varepsilon.
    \end{split}
\end{align*}
Using the elementary inequality $z\geq1+\ln z$ for $z>0$, we obtain
\begin{align}    \label{eq:auxiliary-gaussian-mass-lower}
    \begin{split}
        &\iint_{\mathbb{R}^3\times\mathbb{R}_+}
        \left(
            \frac{\mathcal{G}_{f^\varepsilon}}
            {\Vert\mathcal{G}_{f^\varepsilon}\Vert_{L^\infty}}
        \right)^{1/(3+\delta)}
        f^\varepsilon\,\mathrm{d}I\mathrm{d}v\\
        &\geq
        \rho^\varepsilon
        +\frac{1}{3+\delta}
        \iint_{\mathbb{R}^3\times\mathbb{R}_+}
        f^\varepsilon
        \ln\left(
            \frac{\mathcal{G}_{f^\varepsilon}}
            {\Vert\mathcal{G}_{f^\varepsilon}\Vert_{L^\infty}}
        \right)\,\mathrm{d}I\mathrm{d}v
        =\frac{\rho^\varepsilon}{2}.
    \end{split}
\end{align}
On the other hand, a direct calculation gives
\begin{align}    \label{eq:auxiliary-gaussian-volume}
    \begin{split}
        \iint_{\mathbb{R}^3\times\mathbb{R}_+}
        \left(
            \frac{\mathcal{G}_{f^\varepsilon}}
            {\Vert\mathcal{G}_{f^\varepsilon}\Vert_{L^\infty}}
        \right)^{1/(3+\delta)}
        \,\mathrm{d}I\mathrm{d}v
        &=
        (3+\delta)^{(3+\delta)/2}
        \frac{\sqrt{\det(2\pi\mathbf{\Theta}^\varepsilon)}
        (T^\varepsilon_{\mathrm{int}})^{\delta/2}}
        {\Lambda_\delta}\\
        &=
        (3+\delta)^{(3+\delta)/2}
        \frac{\rho^\varepsilon}
        {\Vert\mathcal{G}_{f^\varepsilon}\Vert_{L^\infty}}.
    \end{split}
\end{align}
We now consider two cases according to the size of $\Vert\polygaussian[f^\varepsilon]\Vert_{L^\infty}$.

\medskip

\noindent\textit{Case 1. $\Vert\polygaussian[f^\varepsilon]\Vert_{L^\infty}\leq K^2$.}
In this case, we immediately have
\begin{align*}
    \iint_{\{\polygaussian[f^\varepsilon]>K^2\}}
    \polygaussian[f^\varepsilon]
    \,\mathrm{d}I\mathrm{d}v=0.
\end{align*}

\medskip

\noindent\textit{Case 2. $\Vert\polygaussian[f^\varepsilon]\Vert_{L^\infty}>K^2$.}
The determinant comparison \eqref{eq:G L lemma claim 1} implies
\begin{align*}
    K^2
    <\Vert\polygaussian[f^\varepsilon]\Vert_{L^\infty}
    \leq\Vert\mathcal{G}_{f^\varepsilon}\Vert_{L^\infty}.
\end{align*}
Splitting the integral in \eqref{eq:auxiliary-gaussian-mass-lower} over the regions $\{f^\varepsilon\leq K/2\}$ and $\{f^\varepsilon>K/2\}$ and applying \eqref{eq:auxiliary-gaussian-volume}, we obtain
\begin{align*}
    \begin{split}
        \frac{\rho^\varepsilon}{2}
        &\leq
        \iint_{\mathbb{R}^3\times\mathbb{R}_+}
        \left(
            \frac{\mathcal{G}_{f^\varepsilon}}
            {\Vert\mathcal{G}_{f^\varepsilon}\Vert_{L^\infty}}
        \right)^{1/(3+\delta)}
        f^\varepsilon\,\mathrm{d}I\mathrm{d}v\\
        &\leq
        \frac{K}{2}
        \iint_{\mathbb{R}^3\times\mathbb{R}_+}
        \left(
            \frac{\mathcal{G}_{f^\varepsilon}}
            {\Vert\mathcal{G}_{f^\varepsilon}\Vert_{L^\infty}}
        \right)^{1/(3+\delta)}
        \,\mathrm{d}I\mathrm{d}v
        +\iint_{\{f^\varepsilon>K/2\}}
        f^\varepsilon\,\mathrm{d}I\mathrm{d}v\\
        &\leq
        \frac{C_\delta}{K}\rho^\varepsilon
        +\iint_{\{f^\varepsilon>K/2\}}
        f^\varepsilon\,\mathrm{d}I\mathrm{d}v.
    \end{split}
\end{align*}
Consequently,
\begin{align*}
    \iint_{\{\polygaussian[f^\varepsilon]>K^2\}}
    \polygaussian[f^\varepsilon]
    \,\mathrm{d}I\mathrm{d}v
    \leq\rho^\varepsilon
    \leq
    2\iint_{\{f^\varepsilon>K/2\}}
    f^\varepsilon\,\mathrm{d}I\mathrm{d}v
    +\frac{C_\delta}{K}\rho^\varepsilon.
\end{align*}

\medskip

Combining the two cases and integrating with respect to $x$, we obtain
\begin{align*}
    \begin{split}
        \iiint_{\{\polygaussian[f^\varepsilon]>K^2\}}
        \polygaussian[f^\varepsilon]
        \,\mathrm{d}I\mathrm{d}v\mathrm{d}x
        &\leq
        2\iiint_{\{f^\varepsilon>K/2\}}
        f^\varepsilon\,\mathrm{d}I\mathrm{d}v\mathrm{d}x
        +\frac{C_\delta}{K}
        \int_{\mathbb{R}^3}\rho^\varepsilon\,\mathrm{d}x\\
        &\leq
        2\iiint_{\{f^\varepsilon>K/2\}}
        f^\varepsilon\,\mathrm{d}I\mathrm{d}v\mathrm{d}x
        +\frac{C}{K},
    \end{split}
\end{align*}
where we used \eqref{eq:step2-f-eps-bdd-new} in the last inequality. This proves \eqref{eq:comparison-value-M-f}.

\medskip

\noindent$\bullet$ \textbf{Proof of \eqref{eq:comparison-M-f-new}.}
We define the local energy scale $m^\varepsilon$ by
\begin{align*}
    \begin{split}
        m^\varepsilon
        &:=
        \frac{1}{\rho^\varepsilon}
        \iint_{\mathbb{R}^3\times\mathbb{R}_+}
        (1+\vert v\vert^2+2I^{2/\delta})
        f^\varepsilon\,\mathrm{d}I\mathrm{d}v\\
        &=1+\vert U^\varepsilon\vert^2
        +\operatorname{tr}\mathbf{\Theta}^\varepsilon
        +\delta T^\varepsilon_{\mathrm{int}}\\
        &=1+\vert U^\varepsilon\vert^2
        +\operatorname{tr}\tensortemptheta[f^\varepsilon]
        +\delta T^\varepsilon_\theta,
    \end{split}
\end{align*}
where the last equality follows from the conservation of total energy. In particular,
\begin{align}    \label{eq:M-first-moment-new}
    \iint_{\mathbb{R}^3\times\mathbb{R}_+}
    (1+\vert v\vert^2+2I^{2/\delta})
    \polygaussian[f^\varepsilon]
    \,\mathrm{d}I\mathrm{d}v
    =\rho^\varepsilon m^\varepsilon.
\end{align}
Moreover, the fourth moment of the polyatomic Gaussian satisfies
\begin{align}    \label{eq:M-mixed-moment-new}
    \begin{split}
        \iint_{\mathbb{R}^3\times\mathbb{R}_+}
        (1+\vert v\vert^2+2I^{2/\delta})^2
        \polygaussian[f^\varepsilon]
        \,\mathrm{d}I\mathrm{d}v
        &=\rho^\varepsilon(m^\varepsilon)^2
        +2\rho^\varepsilon
        \operatorname{tr}\bigl((\tensortemptheta[f^\varepsilon])^2\bigr)\\
        &\quad+4\rho^\varepsilon(U^\varepsilon)^\intercal
        \tensortemptheta[f^\varepsilon]U^\varepsilon
        +2\delta\rho^\varepsilon(T^\varepsilon_\theta)^2\\
        &\leq C_\delta\rho^\varepsilon(m^\varepsilon)^2,
    \end{split}
\end{align}
where we used the positive definiteness of $\tensortemptheta[f^\varepsilon]$ and the definition of $m^\varepsilon$.
For $R\geq1$, we consider the following three cases.

\medskip

\noindent\textit{Case 1. $\vert x\vert^2>R^2/2$.}
Since $\omega_\delta\geq\vert x\vert^2>R^2/2\geq R/2$, it follows from \eqref{eq:M-first-moment-new} that
\begin{align*}
    \begin{split}
        \iint_{\{\omega_\delta>R^2\}}
        (1+\vert v\vert^2+2I^{2/\delta})
        \polygaussian[f^\varepsilon]
        \,\mathrm{d}I\mathrm{d}v
        &\leq\rho^\varepsilon m^\varepsilon\\
        &=
        \iint_{\{\omega_\delta>R/2\}}
        (1+\vert v\vert^2+2I^{2/\delta})
        f^\varepsilon\,\mathrm{d}I\mathrm{d}v.
    \end{split}
\end{align*}

\medskip

\noindent\textit{Case 2. $\vert x\vert^2\leq R^2/2$ and $m^\varepsilon\leq R$.}
On the set $\{\omega_\delta>R^2\}$, we have
\begin{align*}
    1+\vert v\vert^2+2I^{2/\delta}
    =\omega_\delta-\vert x\vert^2
    >\frac{R^2}{2}.
\end{align*}
Thus, \eqref{eq:M-mixed-moment-new} yields
\begin{align*}
    \begin{split}
        \iint_{\{\omega_\delta>R^2\}}
        (1+\vert v\vert^2+2I^{2/\delta})
        \polygaussian[f^\varepsilon]
        \,\mathrm{d}I\mathrm{d}v
        &\leq
        \frac{2}{R^2}
        \iint_{\mathbb{R}^3\times\mathbb{R}_+}
        (1+\vert v\vert^2+2I^{2/\delta})^2
        \polygaussian[f^\varepsilon]
        \,\mathrm{d}I\mathrm{d}v\\
        &\leq\frac{C_\delta}{R^2}
        \rho^\varepsilon(m^\varepsilon)^2
        \leq\frac{C_\delta}{R}\rho^\varepsilon m^\varepsilon.
    \end{split}
\end{align*}

\medskip

\noindent\textit{Case 3. $\vert x\vert^2\leq R^2/2$ and $m^\varepsilon>R$.}
Using $1+\vert v\vert^2+2I^{2/\delta}\leq\omega_\delta$ and $m^\varepsilon>R$, we deduce
\begin{align*}
    \begin{split}
        \iint_{\{\omega_\delta>R/2\}}
        (1+\vert v\vert^2+2I^{2/\delta})
        f^\varepsilon\,\mathrm{d}I\mathrm{d}v
        &=\rho^\varepsilon m^\varepsilon
        -\iint_{\{\omega_\delta\leq R/2\}}
        (1+\vert v\vert^2+2I^{2/\delta})
        f^\varepsilon\,\mathrm{d}I\mathrm{d}v\\
        &\geq\rho^\varepsilon m^\varepsilon
        -\frac{R}{2}\rho^\varepsilon
        \geq\frac12\rho^\varepsilon m^\varepsilon.
    \end{split}
\end{align*}
Therefore, \eqref{eq:M-first-moment-new} gives
\begin{align*}
    \begin{split}
        \iint_{\{\omega_\delta>R^2\}}
        (1+\vert v\vert^2+2I^{2/\delta})
        \polygaussian[f^\varepsilon]
        \,\mathrm{d}I\mathrm{d}v
        &\leq\rho^\varepsilon m^\varepsilon
        \leq2\iint_{\{\omega_\delta>R/2\}}
        (1+\vert v\vert^2+2I^{2/\delta})
        f^\varepsilon\,\mathrm{d}I\mathrm{d}v.
    \end{split}
\end{align*}
Combining the three cases and integrating with respect to $x$, we obtain
\begin{align*}
    \begin{split}
        &\iiint_{\{\omega_\delta>R^2\}}
        (1+\vert v\vert^2+2I^{2/\delta})
        \polygaussian[f^\varepsilon]
        \,\mathrm{d}I\mathrm{d}v\mathrm{d}x\\
        &\leq
        2\iiint_{\{\omega_\delta>R/2\}}
        (1+\vert v\vert^2+2I^{2/\delta})
        f^\varepsilon
        \,\mathrm{d}I\mathrm{d}v\mathrm{d}x\\
        &\quad+
        \frac{C_\delta}{R}
        \iiint_{\mathbb{R}^3\times\mathbb{R}^3\times\mathbb{R}_+}
        (1+\vert v\vert^2+2I^{2/\delta})
        f^\varepsilon
        \,\mathrm{d}I\mathrm{d}v\mathrm{d}x.
    \end{split}
\end{align*}
Applying \eqref{eq:step2-f-eps-bdd-new}, we deduce \eqref{eq:comparison-M-f-new}. This completes the proof.
\end{proof}

\subsection{Propagation of tail estimates and weak compactness}
Using the tail comparison estimates in Proposition~\ref{prop:tail-comparison} together with the mild formulation, we establish the uniform vanishing of the value and energy tails of the approximate solutions and their polyatomic Gaussians on every finite time interval. These estimates provide the tightness and equi-integrability needed to apply the Dunford--Pettis theorem. We first consider the value tails.
\begin{lemma}    \label{lem:equi-integrability-new}
Let $h^\varepsilon$ denote either $f^\varepsilon$ or $\polygaussian[f^\varepsilon]$. Then, for every $T_\ast>0$, we have
\begin{align}    \label{eq:step2-large-values}
    \lim_{K\to\infty}
    \sup_{0<\varepsilon\leq1}\sup_{0\leq t\leq T_\ast}
    \iiint_{h^\varepsilon(t)>K}
    h^\varepsilon(t)
    \,\mathrm{d}I\mathrm{d}v\mathrm{d}x=0.
\end{align}
\end{lemma}

\begin{proof}
Fix $T_\ast>0$. For $K>0$, we define
\begin{align*}
    G_K(t):=
    \sup_{0<\varepsilon\leq1}\sup_{0\leq\tau\leq t}
    \iiint_{f^\varepsilon(\tau)>K}
    f^\varepsilon(\tau)
    \,\mathrm{d}I\mathrm{d}v\mathrm{d}x.
\end{align*}
By \eqref{eq:step2-f-eps-bdd-new}, we have $0\leq G_K(t)\leq C$ for every $t\in[0,T_\ast]$.

\medskip

We first show that $G_K(0)\to0$ as $K\to\infty$. For $K\geq4$, the non-negativity and normalization of the mollifier $\zeta_\varepsilon$ give
\begin{align*}
    \begin{split}
        f_0^\varepsilon
        &\leq\zeta_\varepsilon*f_0+1\\
        &=
        \zeta_\varepsilon*
        \left(f_0\mathds{1}_{\{f_0\leq K/4\}}\right)
        +\zeta_\varepsilon*
        \left(f_0\mathds{1}_{\{f_0>K/4\}}\right)+1\\
        &\leq\frac{K}{2}
        +\zeta_\varepsilon*
        \left(f_0\mathds{1}_{\{f_0>K/4\}}\right).
    \end{split}
\end{align*}
Since $K/2\leq f_0^\varepsilon/2$ on $\{f_0^\varepsilon>K\}$, we have
\begin{align*}
    f_0^\varepsilon
    \leq2\zeta_\varepsilon*
    \left(f_0\mathds{1}_{\{f_0>K/4\}}\right),
    \qquad\text{on }\{f_0^\varepsilon>K\}.
\end{align*}
Thus, Young's convolution inequality yields
\begin{align}    \label{eq:step2-initial-large-values}
    \begin{split}
        G_K(0)
        &\leq2\sup_{0<\varepsilon\leq1}
        \left\Vert
            \zeta_\varepsilon*
            \left(f_0\mathds{1}_{\{f_0>K/4\}}\right)
        \right\Vert_{L^1(\mathbb{R}^7)}\\
        &\leq2\iiint_{f_0>K/4}
        f_0\,\mathrm{d}I\mathrm{d}v\mathrm{d}x
        \longrightarrow0
        \qquad\text{as }K\to\infty.
    \end{split}
\end{align}

\medskip

We now propagate this estimate through the mild formulation. For any non-negative integrable function $h$, any measurable set $A\subset\mathbb{R}^3\times\mathbb{R}^3\times\mathbb{R}_+$ of finite measure, and $s\geq0$, we have
\begin{align*}
    \begin{split}
        \iiint_A h(x-sv,v,I)\,\mathrm{d}I\mathrm{d}v\mathrm{d}x
        &\leq
        \frac{K}{2}|A|
        +\iiint_{h(x-sv,v,I)>K/2}
        h(x-sv,v,I)\,\mathrm{d}I\mathrm{d}v\mathrm{d}x\\
        &=
        \frac{K}{2}|A|
        +\iiint_{h>K/2}
        h\,\mathrm{d}I\mathrm{d}v\mathrm{d}x.
    \end{split}
\end{align*}
Taking $A=\{f^\varepsilon(t)>K\}$ and applying the above estimate to the mild formulation, we obtain
\begin{align*}
    \begin{split}
        \iiint_{f^\varepsilon(t)>K}
        f^\varepsilon(t)\,\mathrm{d}I\mathrm{d}v\mathrm{d}x
        &\leq
        \frac{K}{2}|\{f^\varepsilon(t)>K\}|
        +e^{-\polyconst t}
        \iiint_{f_0^\varepsilon>K/2}
        f_0^\varepsilon\,\mathrm{d}I\mathrm{d}v\mathrm{d}x\\
        &\quad+
        \polyconst\int_0^t e^{-\polyconst(t-s)}
        \iiint_{\polygaussian[f^\varepsilon](s)>K/2}
        \polygaussian[f^\varepsilon](s)
        \,\mathrm{d}I\mathrm{d}v\mathrm{d}x\mathrm{d}s,
    \end{split}
\end{align*}
where we used
\begin{align*}
    e^{-\polyconst t}
    +\polyconst\int_0^t e^{-\polyconst(t-s)}\,\mathrm{d}s=1.
\end{align*}
Since
\begin{align*}
    \frac{K}{2}|\{f^\varepsilon(t)>K\}|
    \leq\frac12
    \iiint_{f^\varepsilon(t)>K}
    f^\varepsilon(t)\,\mathrm{d}I\mathrm{d}v\mathrm{d}x,
\end{align*}
we absorb the first term into the left-hand side. For $K\geq2$, applying \eqref{eq:comparison-value-M-f} with $K$ replaced by $\sqrt{K/2}$, we deduce
\begin{align}    \label{eq:large-value-inequality-new}
    \begin{split}
        \iiint_{f^\varepsilon(t)>K}
        f^\varepsilon(t)\,\mathrm{d}I\mathrm{d}v\mathrm{d}x
        &\leq
        2\iiint_{f_0^\varepsilon>K/2}
        f_0^\varepsilon\,\mathrm{d}I\mathrm{d}v\mathrm{d}x\\
        &\quad+
        4\polyconst\int_0^t
        \iiint_{f^\varepsilon(s)>\sqrt{K/8}}
        f^\varepsilon(s)
        \,\mathrm{d}I\mathrm{d}v\mathrm{d}x\mathrm{d}s
        +\frac{C_{T_\ast}}{\sqrt{K}}.
    \end{split}
\end{align}
Taking the suprema over $0<\varepsilon\leq1$ and $0\leq\tau\leq t$, we obtain
\begin{align}    \label{eq:large-value-propagation}
    G_K(t)
    \leq2G_{K/2}(0)
    +4\polyconst\int_0^t G_{\sqrt{K/8}}(s)\,\mathrm{d}s
    +\frac{C_{T_\ast}}{\sqrt{K}}.
\end{align}
Since $G_K(t)$ is non-increasing in $K$, the limit
\begin{align*}
    G_\infty(t):=\lim_{K\to\infty}G_K(t)
\end{align*}
exists for every $t\in[0,T_\ast]$. Moreover, $G_K$ is non-decreasing in time and uniformly bounded. Letting $K\to\infty$ in \eqref{eq:large-value-propagation} and applying the dominated convergence theorem together with \eqref{eq:step2-initial-large-values}, we obtain
\begin{align*}
    0\leq G_\infty(t)
    \leq4\polyconst\int_0^t G_\infty(s)\,\mathrm{d}s.
\end{align*}
Therefore, Gr\"onwall's inequality gives $G_\infty(t)=0$ for every $t\in[0,T_\ast]$, which proves \eqref{eq:step2-large-values} for $f^\varepsilon$. Applying \eqref{eq:comparison-value-M-f} again, we deduce
\begin{align*}
    \begin{split}
        &\sup_{0<\varepsilon\leq1}\sup_{0\leq t\leq T_\ast}
        \iiint_{\polygaussian[f^\varepsilon](t)>K^2}
        \polygaussian[f^\varepsilon](t)
        \,\mathrm{d}I\mathrm{d}v\mathrm{d}x\\
        &\leq2G_{K/2}(T_\ast)+\frac{C}{K}
        \longrightarrow0
        \qquad\text{as }K\to\infty.
    \end{split}
\end{align*}
This proves \eqref{eq:step2-large-values} for $\polygaussian[f^\varepsilon]$ and completes the proof.
\end{proof}

We next derive the uniform vanishing of the energy tail using the tail comparison estimate \eqref{eq:comparison-M-f-new} in Proposition~\ref{prop:tail-comparison}.
\begin{lemma}    \label{lem:uniform-weighted-tails-new}
Let $h^\varepsilon$ denote either $f^\varepsilon$ or $\polygaussian[f^\varepsilon]$. Then, for every $T_\ast>0$, we have
\begin{align}    \label{eq:tail-f-new}
    \lim_{R\to\infty}
    \sup_{0<\varepsilon\leq1}\sup_{0\leq t\leq T_\ast}
    \iiint_{\omega_\delta>R^2}
    (1+\vert v\vert^2+2I^{2/\delta})
    h^\varepsilon(t)
    \,\mathrm{d}I\mathrm{d}v\mathrm{d}x=0.
\end{align}
\end{lemma}

\begin{proof}
Fix $T_\ast>0$. For $L>0$, we define
\begin{align*}
    F_L(t):=
    \sup_{0<\varepsilon\leq1}\sup_{0\leq\tau\leq t}
    \iiint_{\omega_\delta>L}
    (1+\vert v\vert^2+2I^{2/\delta})
    f^\varepsilon(\tau)
    \,\mathrm{d}I\mathrm{d}v\mathrm{d}x.
\end{align*}
By \eqref{eq:step2-f-eps-bdd-new}, we have $0\leq F_L(t)\leq C$ for every $t\in[0,T_\ast]$.

\medskip

We first show that $F_L(0)\to0$ as $L\to\infty$. To this end, we observe that
\begin{align*}
    \begin{split}
        (1+\vert v\vert^2+2I^{2/\delta})
        \mathds{1}_{\{\omega_\delta(x,v,I)>R^2\}}
        \leq C_\delta
        (1+\vert u\vert^2+2J^{2/\delta})
        \mathds{1}_{\{\omega_\delta(y,u,J)>R^2/C_\delta\}}
    \end{split}
\end{align*}
whenever $|(x,v,I)-(y,u,J)|\leq1$ and $I,J\geq0$. Using this observation together with the support and normalization of $\zeta_\varepsilon$ in \eqref{eq:step1-f0-new}, we obtain
\begin{align*}
    \begin{split}
        F_{R^2}(0)
        &\leq C_\delta
        \iiint_{\omega_\delta>R^2/C_\delta}
        (1+\vert v\vert^2+2I^{2/\delta})
        f_0\,\mathrm{d}I\mathrm{d}v\mathrm{d}x\\
        &\quad+
        \iiint_{\omega_\delta>R^2}
        (1+\vert v\vert^2+2I^{2/\delta})
        \langle x\rangle^{-r}e^{-\vert v\vert^2-I^{2/\delta}}
        \,\mathrm{d}I\mathrm{d}v\mathrm{d}x.
    \end{split}
\end{align*}
Since both terms on the right-hand side tend to zero as $R\to\infty$ by \eqref{eq:intro-weak-data} and the assumption $r>3$, we deduce
\begin{align}    \label{eq:f0-tail-vanish-new}
    \lim_{R\to\infty}F_{R^2}(0)=0.
\end{align}

\medskip

We now propagate this estimate through the mild formulation. For any $s\in[0,T_\ast]$, we have
\begin{align*}
    \begin{split}
        \omega_\delta(x+sv,v,I)
        \leq1+2\vert x\vert^2+(1+2T_\ast^2)\vert v\vert^2+2I^{2/\delta}
        \leq C_{T_\ast}\omega_\delta(x,v,I).
    \end{split}
\end{align*}
Thus, for any non-negative function $h$, a change of variables in $x$ gives
\begin{align}    \label{eq:comparison-transport-new}
    \begin{split}
        &\iiint_{\omega_\delta>R^2}
        (1+\vert v\vert^2+2I^{2/\delta})
        h(x-sv,v,I)\,\mathrm{d}I\mathrm{d}v\mathrm{d}x\\
        &\leq
        \iiint_{\omega_\delta>R^2/C_{T_\ast}}
        (1+\vert v\vert^2+2I^{2/\delta})
        h(x,v,I)\,\mathrm{d}I\mathrm{d}v\mathrm{d}x.
    \end{split}
\end{align}
Applying \eqref{eq:comparison-transport-new} to the mild formulation of $f^\varepsilon(t)$, we obtain
\begin{align*}
    \begin{split}
        &\iiint_{\omega_\delta>R^2}
        (1+\vert v\vert^2+2I^{2/\delta})
        f^\varepsilon(t)\,\mathrm{d}I\mathrm{d}v\mathrm{d}x\\
        &\leq
        \iiint_{\omega_\delta>R^2/C_{T_\ast}}
        (1+\vert v\vert^2+2I^{2/\delta})
        f_0^\varepsilon\,\mathrm{d}I\mathrm{d}v\mathrm{d}x\\
        &\quad+
        \polyconst\int_0^t
        \iiint_{\omega_\delta>R^2/C_{T_\ast}}
        (1+\vert v\vert^2+2I^{2/\delta})
        \polygaussian[f^\varepsilon](s)
        \,\mathrm{d}I\mathrm{d}v\mathrm{d}x\mathrm{d}s.
    \end{split}
\end{align*}
For $R\geq\sqrt{C_{T_\ast}}$, applying \eqref{eq:comparison-M-f-new} with $R$ replaced by $R/\sqrt{C_{T_\ast}}$, we deduce
\begin{align*}
    \begin{split}
        &\iiint_{\omega_\delta>R^2}
        (1+\vert v\vert^2+2I^{2/\delta})
        f^\varepsilon(t)\,\mathrm{d}I\mathrm{d}v\mathrm{d}x\\
        &\leq
        F_{R^2/C_{T_\ast}}(0)
        +2\polyconst\int_0^t
        \iiint_{\omega_\delta>R/(2\sqrt{C_{T_\ast}})}
        (1+\vert v\vert^2+2I^{2/\delta})
        f^\varepsilon(s)
        \,\mathrm{d}I\mathrm{d}v\mathrm{d}x\mathrm{d}s\\
        &\quad+\frac{C\polyconst T_\ast\sqrt{C_{T_\ast}}}{R}.
    \end{split}
\end{align*}
Taking the suprema over $0<\varepsilon\leq1$ and $0\leq\tau\leq t$, we obtain
\begin{align}    \label{eq:energy-tail-propagation}
    F_{R^2}(t)
    \leq F_{R^2/C_{T_\ast}}(0)
    +2\polyconst\int_0^t
    F_{R/(2\sqrt{C_{T_\ast}})}(s)\,\mathrm{d}s
    +\frac{C\polyconst T_\ast\sqrt{C_{T_\ast}}}{R}.
\end{align}
Since $F_L(t)$ is non-increasing in $L$, the limit
\begin{align*}
    F_\infty(t):=\lim_{L\to\infty}F_L(t)
\end{align*}
exists for every $t\in[0,T_\ast]$. Moreover, $F_L$ is non-decreasing in time and uniformly bounded. Letting $R\to\infty$ in \eqref{eq:energy-tail-propagation} and applying the dominated convergence theorem together with \eqref{eq:f0-tail-vanish-new}, we obtain
\begin{align*}
    0\leq F_\infty(t)
    \leq2\polyconst\int_0^t F_\infty(s)\,\mathrm{d}s.
\end{align*}
Therefore, Gr\"onwall's inequality gives $F_\infty(t)=0$ for every $t\in[0,T_\ast]$, which proves \eqref{eq:tail-f-new} for $f^\varepsilon$. Applying \eqref{eq:comparison-M-f-new} again, we deduce
\begin{align*}
    \begin{split}
        &\sup_{0<\varepsilon\leq1}\sup_{0\leq t\leq T_\ast}
        \iiint_{\omega_\delta>R^2}
        (1+\vert v\vert^2+2I^{2/\delta})
        \polygaussian[f^\varepsilon](t)
        \,\mathrm{d}I\mathrm{d}v\mathrm{d}x\\
        &\leq2F_{R/2}(T_\ast)+\frac{C}{R}
        \longrightarrow0
        \qquad\text{as }R\to\infty.
    \end{split}
\end{align*}
This proves \eqref{eq:tail-f-new} for $\polygaussian[f^\varepsilon]$.
\end{proof}

Combining the preceding two tail estimates, we obtain the following weak compactness result.

\begin{corollary}    \label{lem:weakcompact-new}
For every $T_\ast>0$, the families
\begin{align*}
    \bigl\{(1+\vert v\vert^2+2I^{2/\delta})f^\varepsilon\bigr\}_\varepsilon,
    \qquad
    \bigl\{(1+\vert v\vert^2+2I^{2/\delta})\polygaussian[f^\varepsilon]\bigr\}_\varepsilon
\end{align*}
are relatively weakly compact in $L^1((0,T_\ast)\times\mathbb{R}^3\times\mathbb{R}^3\times\mathbb{R}_+)$. Moreover, there exist a subsequence, still denoted by $f^\varepsilon$, and a non-negative function $f$ such that
\begin{align}    \label{eq:weighted-weak-new}
    (1,v,v\otimes v,I^{2/\delta})f^\varepsilon
    \rightharpoonup
    (1,v,v\otimes v,I^{2/\delta})f
    \qquad\text{weakly in }L^1.
\end{align}
\end{corollary}

\begin{proof}
Fix $T_\ast>0$, and let $h^\varepsilon$ denote either $f^\varepsilon$ or $\polygaussian[f^\varepsilon]$. By \eqref{eq:step2-f-eps-bdd-new} and Lemma~\ref{lem:uniform-weighted-tails-new}, the family $\{(1+\vert v\vert^2+2I^{2/\delta})h^\varepsilon\}_\varepsilon$ is uniformly bounded in $L^1$ and tight. Thus, to apply the Dunford--Pettis theorem, it remains to verify the equi-integrability of this family.
Let $A\subset(0,T_\ast)\times\mathbb{R}^3\times\mathbb{R}^3\times\mathbb{R}_+$ be a measurable set. For $R,K>1$, we have
\begin{align*}
    \begin{split}
        &\int_A
        (1+\vert v\vert^2+2I^{2/\delta})
        h^\varepsilon
        \,\mathrm{d}I\mathrm{d}v\mathrm{d}x\mathrm{d}t\\
        &\leq
        R^2\int_A h^\varepsilon
        \,\mathrm{d}I\mathrm{d}v\mathrm{d}x\mathrm{d}t
        +\int_0^{T_\ast}
        \iiint_{\omega_\delta>R^2}
        (1+\vert v\vert^2+2I^{2/\delta})
        h^\varepsilon
        \,\mathrm{d}I\mathrm{d}v\mathrm{d}x\mathrm{d}t\\
        &\leq
        R^2K|A|
        +R^2\int_0^{T_\ast}
        \iiint_{h^\varepsilon(t)>K}
        h^\varepsilon(t)
        \,\mathrm{d}I\mathrm{d}v\mathrm{d}x\mathrm{d}t\\
        &\quad+
        \int_0^{T_\ast}
        \iiint_{\omega_\delta>R^2}
        (1+\vert v\vert^2+2I^{2/\delta})
        h^\varepsilon
        \,\mathrm{d}I\mathrm{d}v\mathrm{d}x\mathrm{d}t.
    \end{split}
\end{align*}
Given $\eta>0$, we first choose $R$ by Lemma~\ref{lem:uniform-weighted-tails-new} and then $K$ by Lemma~\ref{lem:equi-integrability-new} so that each of the last two terms is bounded by $\eta/3$ uniformly in $\varepsilon$. Then, whenever $|A|\leq\eta/(3R^2K)$, we obtain
\begin{align*}
    \sup_{0<\varepsilon\leq1}
    \int_A
    (1+\vert v\vert^2+2I^{2/\delta})
    h^\varepsilon
    \,\mathrm{d}I\mathrm{d}v\mathrm{d}x\mathrm{d}t
    \leq\eta.
\end{align*}
This proves the equi-integrability of the weighted families. Therefore, the Dunford--Pettis theorem yields the relative weak compactness of both families.

\medskip

Consequently, after passage to a subsequence as $\varepsilon\to0$, there exists a non-negative function $F$ such that
\begin{align*}
    (1+\vert v\vert^2+2I^{2/\delta})f^\varepsilon
    \rightharpoonup F
    \qquad\text{weakly in }L^1.
\end{align*}
Setting
\begin{align*}
    f:=\frac{F}{1+\vert v\vert^2+2I^{2/\delta}},
\end{align*}
we obtain \eqref{eq:weighted-weak-new} since, for each $\psi\in\{1,v_i,v_iv_j,I^{2/\delta}:1\leq i,j\leq3\}$, we have
\begin{align*}
    \frac{\psi}{1+\vert v\vert^2+2I^{2/\delta}}\in L^\infty.
\end{align*}
This completes the proof.
\end{proof}

\subsection{Passage to the limit}
To pass to the limit in the collision term, we need to identify $\polygaussian[f]$ as the weak limit of $\polygaussian[f^\varepsilon]$. Since the polyatomic Gaussian depends nonlinearly on the macroscopic moments, the weak convergence obtained in Corollary~\ref{lem:weakcompact-new} alone is insufficient. We therefore apply the velocity averaging lemma to establish the strong $L^1$ convergence of the macroscopic moments.

\begin{lemma}    \label{lem:strongmoments-new}
Fix $T_\ast>0$, and let $f$ be obtained in Corollary~\ref{lem:weakcompact-new}. After passage to a further subsequence,
\begin{align}    \label{eq:strong-moments-new}
    \iint_{\mathbb{R}^3\times\mathbb{R}_+}
    \begin{pmatrix}
        1\\
        v\\
        v\otimes v\\
        I^{2/\delta}
    \end{pmatrix}
    f^\varepsilon\,\mathrm{d}I\mathrm{d}v
    \longrightarrow
    \iint_{\mathbb{R}^3\times\mathbb{R}_+}
    \begin{pmatrix}
        1\\
        v\\
        v\otimes v\\
        I^{2/\delta}
    \end{pmatrix}
    f\,\mathrm{d}I\mathrm{d}v
\end{align}
strongly in $L^1((0,T_\ast)\times\mathbb{R}^3)$. On the non-vacuum set
\begin{align}    \label{eq:strongmoments-nonvacuum-set-new}
    E:=\{(t,x)\in(0,T_\ast)\times\mathbb{R}^3:\rho(t,x)>0\},
\end{align}
the macroscopic fields satisfy
\begin{align*}
    \begin{gathered}
        U^\varepsilon\to U,\qquad
        \mathbf{\Theta}^\varepsilon\to\mathbf{\Theta},\qquad
        T_{\mathrm{int}}^\varepsilon\to T_{\mathrm{int}},\\
        T_{\mathrm{tr}}^\varepsilon\to T_{\mathrm{tr}},\qquad
        T_\delta^\varepsilon\to T_\delta,\qquad
        T_\theta^\varepsilon\to T_\theta,\qquad
        \tensortemptheta[f^\varepsilon]\to\tensortemptheta[f]
    \end{gathered}
\end{align*}
for almost every $(t,x)\in E$. All limiting macroscopic fields are computed from $f$, and tensor convergence is understood in the Frobenius norm.
\end{lemma}

\begin{proof}
Let $\psi\in\{1,v_i,v_iv_j,I^{2/\delta}:1\leq i,j\leq3\}$. Since $\psi/(1+\vert v\vert^2+2I^{2/\delta})$ is bounded, the map
\begin{align*}
    H\mapsto\int_{\mathbb{R}_+}
    \frac{\psi(v,I)}{1+\vert v\vert^2+2I^{2/\delta}}
    H(t,x,v,I)\,\mathrm{d}I
\end{align*}
is a bounded linear map from $L^1((0,T_\ast)\times\mathbb{R}^3\times\mathbb{R}^3\times\mathbb{R}_+)$ into $L^1((0,T_\ast)\times\mathbb{R}^3\times\mathbb{R}^3)$. Consequently, Corollary~\ref{lem:weakcompact-new} implies that both
\begin{align*}
    \left\{\int_{\mathbb{R}_+}\psi f^\varepsilon\,\mathrm{d}I\right\}_\varepsilon,
    \qquad
    \left\{\int_{\mathbb{R}_+}\psi\polygaussian[f^\varepsilon]\,\mathrm{d}I\right\}_\varepsilon
\end{align*}
are relatively weakly compact in $L^1((0,T_\ast)\times\mathbb{R}^3\times\mathbb{R}^3)$.
On the other hand, multiplying \eqref{eq:step2-app-sol-new} by $\psi$ and integrating with respect to $I$, we obtain
\begin{align*}
    (\partial_t+v\cdot\nabla_x)
    \int_{\mathbb{R}_+}\psi f^\varepsilon\,\mathrm{d}I
    =
    \polyconst\int_{\mathbb{R}_+}
    \psi\bigl(\polygaussian[f^\varepsilon]-f^\varepsilon\bigr)
    \,\mathrm{d}I
\end{align*}
in the sense of distributions. Here the integration in $I$ is justified by first taking smooth cutoffs supported in $0<I<\infty$ and then using \eqref{eq:step2-f-eps-bdd-new}. Thus, the family
\begin{align*}
    \left\{
        (\partial_t+v\cdot\nabla_x)
        \int_{\mathbb{R}_+}\psi f^\varepsilon\,\mathrm{d}I
    \right\}_\varepsilon
\end{align*}
is also relatively weakly compact in $L^1((0,T_\ast)\times\mathbb{R}^3\times\mathbb{R}^3)$.
Therefore, applying the velocity averaging lemma \cite{golse1988regularity,perthame1989global} with a smooth cutoff in $v$, we obtain the local strong $L^1$ convergence of the truncated moments. By Lemma~\ref{lem:uniform-weighted-tails-new}, we may remove the velocity cutoff and control the spatial tails uniformly in $\varepsilon$. Together with \eqref{eq:step2-f-eps-bdd-new} near $t=0$ and $t=T_\ast$, this yields the global strong $L^1$ convergence in \eqref{eq:strong-moments-new}, where the limits are identified by Corollary~\ref{lem:weakcompact-new}.

\medskip

After passage to a further subsequence, all the moment components in \eqref{eq:strong-moments-new} converge almost everywhere. In particular, on the non-vacuum set $E$, we have $\rho^\varepsilon\to\rho>0$. Therefore,
\begin{align*}
    \begin{split}
        U^\varepsilon
        &=
        \frac{1}{\rho^\varepsilon}
        \iint_{\mathbb{R}^3\times\mathbb{R}_+}
        vf^\varepsilon\,\mathrm{d}I\mathrm{d}v
        \longrightarrow U,\\
        \mathbf{\Theta}^\varepsilon
        &=
        \frac{1}{\rho^\varepsilon}
        \iint_{\mathbb{R}^3\times\mathbb{R}_+}
        v\otimes vf^\varepsilon\,\mathrm{d}I\mathrm{d}v
        -U^\varepsilon\otimes U^\varepsilon
        \longrightarrow\mathbf{\Theta},\\
        T^\varepsilon_{\mathrm{int}}
        &=
        \frac{2}{\delta\rho^\varepsilon}
        \iint_{\mathbb{R}^3\times\mathbb{R}_+}
        I^{2/\delta}f^\varepsilon\,\mathrm{d}I\mathrm{d}v
        \longrightarrow T_{\mathrm{int}}.
    \end{split}
\end{align*}
The convergence of $T^\varepsilon_{\mathrm{tr}}$, $T^\varepsilon_\delta$, $T^\varepsilon_\theta$, and $\tensortemptheta[f^\varepsilon]$ follows directly from their definitions.
\end{proof}

We now use the almost-everywhere convergence of the macroscopic fields on the non-vacuum set $E$ to identify the weak limit of $\polygaussian[f^\varepsilon]$.

\begin{lemma}    \label{lem:gaussian-limit-identification-new}
Fix $T_\ast>0$, and take the subsequence in Lemma~\ref{lem:strongmoments-new}. After passage to a further subsequence,
\begin{align*}
    \polygaussian[f^\varepsilon]
    \rightharpoonup\polygaussian[f]
    \qquad\text{weakly in }
    L^1((0,T_\ast)\times\mathbb{R}^3\times\mathbb{R}^3\times\mathbb{R}_+).
\end{align*}
\end{lemma}

\begin{proof}
By Corollary~\ref{lem:weakcompact-new}, after passage to a further subsequence, there exists a non-negative function $\overline{\mathcal{M}}$ such that
\begin{align*}
    \polygaussian[f^\varepsilon]
    \rightharpoonup\overline{\mathcal{M}}
    \qquad\text{weakly in }
    L^1((0,T_\ast)\times\mathbb{R}^3\times\mathbb{R}^3\times\mathbb{R}_+).
\end{align*}
Since $\polygaussian[f^\varepsilon]$ and $f^\varepsilon$ have the same local mass, the weak convergence of the Gaussians and \eqref{eq:strong-moments-new} imply that
\begin{align}    \label{eq:gaussian-limit-mass}
    \iint_{\mathbb{R}^3\times\mathbb{R}_+}
    \overline{\mathcal{M}}\,\mathrm{d}I\mathrm{d}v
    =\rho
    =
    \iint_{\mathbb{R}^3\times\mathbb{R}_+}
    \polygaussian[f]\,\mathrm{d}I\mathrm{d}v
\end{align}
for almost every $(t,x)\in(0,T_\ast)\times\mathbb{R}^3$.

\medskip

For almost every $(t,x)$ in the non-vacuum set $E$ defined in \eqref{eq:strongmoments-nonvacuum-set-new}, we have $f(t,x,\cdot,\cdot)\in L^1_2$ and $\rho(t,x)>0$. By Lemma~\ref{lem:theta-positive-definite}, $\tensortemptheta[f]$ is positive definite and $T_\theta>0$. Moreover, Lemma~\ref{lem:strongmoments-new} gives
\begin{align*}
    \rho^\varepsilon\to\rho,\qquad
    U^\varepsilon\to U,\qquad
    \tensortemptheta[f^\varepsilon]\to\tensortemptheta[f],
    \qquad
    T_\theta^\varepsilon\to T_\theta.
\end{align*}
The continuity of the determinant and matrix inversion on the positive definite matrices therefore yields
\begin{align*}
    \det(\tensortemptheta[f^\varepsilon])
    \to\det(\tensortemptheta[f])>0,
    \qquad
    \bigl(\tensortemptheta[f^\varepsilon]\bigr)^{-1}
    \to\bigl(\tensortemptheta[f]\bigr)^{-1}.
\end{align*}
Substituting these limits into \eqref{Eq: Poly_Gaussian}, we obtain
\begin{align*}
    \polygaussian[f^\varepsilon](t,x,v,I)
    \longrightarrow\polygaussian[f](t,x,v,I)
\end{align*}
for almost every $(t,x)\in E$ and every $(v,I)\in\mathbb{R}^3\times\mathbb{R}_+$.
For any non-negative $\varphi\in L^\infty((0,T_\ast)\times\mathbb{R}^3\times\mathbb{R}^3\times\mathbb{R}_+)$, Fatou's lemma and the weak convergence of the Gaussians give
\begin{align*}
    \begin{split}
        \iint_E
        \iint_{\mathbb{R}^3\times\mathbb{R}_+}
        \polygaussian[f]\varphi
        \,\mathrm{d}I\mathrm{d}v\mathrm{d}x\mathrm{d}t
        &\leq\liminf_{\varepsilon\to0}
        \iint_E
        \iint_{\mathbb{R}^3\times\mathbb{R}_+}
        \polygaussian[f^\varepsilon]\varphi
        \,\mathrm{d}I\mathrm{d}v\mathrm{d}x\mathrm{d}t\\
        &=
        \iint_E
        \iint_{\mathbb{R}^3\times\mathbb{R}_+}
        \overline{\mathcal{M}}\varphi
        \,\mathrm{d}I\mathrm{d}v\mathrm{d}x\mathrm{d}t.
    \end{split}
\end{align*}
Since $\varphi$ is arbitrary, we deduce
\begin{align*}
    \polygaussian[f]\leq\overline{\mathcal{M}}
    \qquad\text{almost everywhere on }
    E\times\mathbb{R}^3\times\mathbb{R}_+.
\end{align*}
On the other hand, since $\polygaussian[f]=0$ on the vacuum set and $\overline{\mathcal{M}}\geq0$, the same inequality holds on $E^c\times\mathbb{R}^3\times\mathbb{R}_+$. Thus, $\overline{\mathcal{M}}-\polygaussian[f]$ is non-negative almost everywhere. Together with \eqref{eq:gaussian-limit-mass}, this implies
\begin{align*}
    \overline{\mathcal{M}}=\polygaussian[f]
    \qquad\text{almost everywhere on }
    (0,T_\ast)\times\mathbb{R}^3\times\mathbb{R}^3\times\mathbb{R}_+.
\end{align*}
This completes the proof.
\end{proof}

We now pass to the limit in the weak formulation and complete the proof of Theorem~\ref{thm:weak}.

\begin{proof}[\textbf{Proof of Theorem~\ref{thm:weak}}]
By a diagonal argument on the intervals $(0,n)$, $n\in\mathbb{N}$, we may assume that the convergences in Corollary~\ref{lem:weakcompact-new} and Lemmas~\ref{lem:strongmoments-new} and~\ref{lem:gaussian-limit-identification-new} hold on every finite time interval.
Fix $T_\ast>0$. Since each $f^\varepsilon$ satisfies the weak formulation with initial datum $f_0^\varepsilon$, the weak convergence of $f^\varepsilon$ and $\polygaussian[f^\varepsilon]$, together with the convergence $f_0^\varepsilon\to f_0$ in $L^1_2$, allows us to pass to the limit in the weak formulation to obtain \eqref{eq:intro-weak-form}. Moreover, the weighted integrability of $f$ implies that $f(t,x,\cdot,\cdot)\in L^1_2$ for almost every $(t,x)$, so that $\polygaussian[f]$ is well-defined. Thus, $f$ is a global weak solution of \eqref{eq:ES-BGK-eq}.

By \eqref{eq:weighted-weak-new} and the equality of the local mass and total energy of $f$ and $\polygaussian[f]$, we have $f,\polygaussian[f]\in L^1(0,T_\ast;L^1_2)$. Thus, integrating \eqref{eq:ES-BGK-eq} along characteristics and using the continuity of translations in $L^1_2$, we obtain
\begin{align*}
    f\in\mathcal{C}\bigl([0,\infty);L^1_2(\mathbb{R}^3\times\mathbb{R}^3\times\mathbb{R}_+)\bigr),
    \qquad f(0)=f_0.
\end{align*}
Moreover, splitting the time integral in \eqref{eq:intro-mild-form} at $s$, we have, for every $0\leq s\leq t\leq T_\ast$,
\begin{align}    \label{eq:polyatomic-mild-form-restarted}
    \begin{split}
        f(t,x,v,I)
        &=e^{-\polyconst(t-s)}f(s,x-(t-s)v,v,I)\\
        &\quad+\polyconst\int_s^t e^{-\polyconst(t-\tau)}
        \polygaussian[f](\tau,x-(t-\tau)v,v,I)\,\mathrm{d}\tau.
    \end{split}
\end{align}
The conservation laws \eqref{eq:endpoint-conservation-laws} follow directly from the cancellation property of the relaxation operator.

\medskip

We now assume in addition that $f_0$ satisfies \eqref{eq:intro-weak-entropy-data}. Fix $q>5+\delta$ and $r>5$. Then, the standard properties of truncation and mollification together with Jensen's inequality yield
\begin{align}    \label{eq:weak-initial-entropy-bound}
    \sup_{0<\varepsilon\leq1}
    \iiint_{\mathbb{R}^3\times\mathbb{R}^3\times\mathbb{R}_+}
    \omega_\delta f_0^\varepsilon
    \,\mathrm{d}I\mathrm{d}v\mathrm{d}x
    \leq C,
    \qquad
    \sup_{0<\varepsilon\leq1}
    \mathcal{H}[f_0^\varepsilon]\leq C,
\end{align}
where we also used $(a+b)\ln(a+b)\leq a\ln a+b\ln b+(a+b)\ln2$ for $a,b\geq0$.

\medskip

For the second spatial moment, the local conservation of mass and \eqref{eq:step2-f-eps-bdd-new} give
\begin{align*}
    \begin{split}
        \frac{\mathrm{d}}{\mathrm{d}t}
        \iiint_{\mathbb{R}^3\times\mathbb{R}^3\times\mathbb{R}_+}
        \vert x\vert^2f^\varepsilon
        \,\mathrm{d}I\mathrm{d}v\mathrm{d}x
        &=
        2\iiint_{\mathbb{R}^3\times\mathbb{R}^3\times\mathbb{R}_+}
        x\cdot vf^\varepsilon
        \,\mathrm{d}I\mathrm{d}v\mathrm{d}x\\
        &\leq
        \iiint_{\mathbb{R}^3\times\mathbb{R}^3\times\mathbb{R}_+}
        \vert x\vert^2f^\varepsilon
        \,\mathrm{d}I\mathrm{d}v\mathrm{d}x+C.
    \end{split}
\end{align*}
For each fixed $\varepsilon$, this computation is justified by a standard cutoff argument using \eqref{eq:endpoint-solution-Linfty-bound} and $r>5$. Applying Gr\"onwall's inequality together with \eqref{eq:weak-initial-entropy-bound} and \eqref{eq:step2-f-eps-bdd-new}, we obtain
\begin{align}    \label{eq:weak-spatial-second-moment}
    \sup_{0<\varepsilon\leq1}
    \sup_{0\leq t\leq T_\ast}
    \iiint_{\mathbb{R}^3\times\mathbb{R}^3\times\mathbb{R}_+}
    \omega_\delta f^\varepsilon(t)
    \,\mathrm{d}I\mathrm{d}v\mathrm{d}x
    \leq C_{T_\ast}.
\end{align}
On the other hand, applying the entropy dissipation inequality \eqref{eq:endpoint-entropy-dissipation} to $f^\varepsilon$ and using \eqref{eq:weak-initial-entropy-bound} and \eqref{eq:weak-spatial-second-moment}, we deduce
\begin{align}    \label{eq:weak-approximate-entropy-bound}
    \begin{split}
        &\iiint_{\mathbb{R}^3\times\mathbb{R}^3\times\mathbb{R}_+}
        f^\varepsilon(t)\vert\ln f^\varepsilon(t)\vert
        \,\mathrm{d}I\mathrm{d}v\mathrm{d}x\\
        &\leq
        \mathcal{H}[f^\varepsilon(t)]
        +2\iiint_{\mathbb{R}^3\times\mathbb{R}^3\times\mathbb{R}_+}
        \omega_\delta f^\varepsilon(t)
        \,\mathrm{d}I\mathrm{d}v\mathrm{d}x+C_\delta\\
        &\leq
        \mathcal{H}[f_0^\varepsilon]
        +2\iiint_{\mathbb{R}^3\times\mathbb{R}^3\times\mathbb{R}_+}
        \omega_\delta f^\varepsilon(t)
        \,\mathrm{d}I\mathrm{d}v\mathrm{d}x+C_\delta\\
        &\leq C_{T_\ast},
    \end{split}
\end{align}
where we used the elementary inequality
\begin{align}    \label{eq:weak-elementary-entropy}
    z\vert\ln z\vert\leq z\ln z+2az+2e^{-a},
    \qquad z,a\geq0,
\end{align}
with $z=f^\varepsilon(t)$ and $a=\omega_\delta$. Here the constant $C_\delta$ is given by
\begin{align*}
    C_\delta
    :=2\iiint_{\mathbb{R}^3\times\mathbb{R}^3\times\mathbb{R}_+}
    e^{-\omega_\delta}
    \,\mathrm{d}I\mathrm{d}v\mathrm{d}x
    =\frac{2\pi^3}{e\,2^{\delta/2}\Lambda_\delta}
    <\infty.
\end{align*}

\medskip

We next pass the preceding estimates to the limit. For each fixed $t\in[0,T_\ast]$, testing the mild formulation against an arbitrary bounded function and using Lemma~\ref{lem:gaussian-limit-identification-new} together with the convergence $f_0^\varepsilon\to f_0$ in $L^1_2$, we obtain
\begin{align*}
    f^\varepsilon(t)\rightharpoonup f(t)
    \qquad\text{weakly in }
    L^1(\mathbb{R}^3\times\mathbb{R}^3\times\mathbb{R}_+).
\end{align*}
By \eqref{eq:weak-elementary-entropy}, we have
\begin{align*}
    0\leq
    (\omega_\delta+\vert\ln z\vert)z
    \leq
    (3\omega_\delta+\ln z)z+2e^{-\omega_\delta},
    \qquad z\geq0.
\end{align*}
Since the right-hand side is non-negative and convex in $z$, weak lower semicontinuity together with \eqref{eq:weak-spatial-second-moment} and \eqref{eq:weak-approximate-entropy-bound} yields
\begin{align*}
    \begin{split}
        &\iiint_{\mathbb{R}^3\times\mathbb{R}^3\times\mathbb{R}_+}
        \bigl(\omega_\delta+\vert\ln f(t)\vert\bigr)f(t)
        \,\mathrm{d}I\mathrm{d}v\mathrm{d}x\\
        &\leq
        \liminf_{\varepsilon\to0}
        \iiint_{\mathbb{R}^3\times\mathbb{R}^3\times\mathbb{R}_+}
        \bigl(3\omega_\delta+\ln f^\varepsilon(t)\bigr)
        f^\varepsilon(t)
        \,\mathrm{d}I\mathrm{d}v\mathrm{d}x+C_\delta\\
        &\leq C_{T_\ast}.
    \end{split}
\end{align*}
Taking the supremum over $0\leq t\leq T_\ast$, we obtain \eqref{eq:weak-entropy-absolute}.

\medskip

Finally, let $\mathcal{G}_f$ denote the auxiliary Gaussian defined in the proof of Proposition~\ref{prop:tail-comparison} with $f^\varepsilon$ replaced by $f$. On the non-vacuum set, we have
\begin{align*}
    \begin{split}
        \iint_{\mathbb{R}^3\times\mathbb{R}_+}
        \polygaussian[f]\ln\polygaussian[f]
        \,\mathrm{d}I\mathrm{d}v
        &\leq
        \iint_{\mathbb{R}^3\times\mathbb{R}_+}
        \mathcal{G}_f\ln\mathcal{G}_f
        \,\mathrm{d}I\mathrm{d}v\\
        &\leq
        \iint_{\mathbb{R}^3\times\mathbb{R}_+}
        f\ln f\,\mathrm{d}I\mathrm{d}v,
    \end{split}
\end{align*}
where the first inequality follows from \eqref{eq:G L lemma claim 1} and the second from the convexity of $z\ln z$ and the equality of the moments of $f$ and $\mathcal{G}_f$ against $1$, $v$, $v\otimes v$, and $I^{2/\delta}$. The same inequalities hold trivially on the vacuum set upon setting $\mathcal{G}_f=0$. Combining this entropy comparison with \eqref{eq:weak-elementary-entropy} and the equality of the local mass and total energy of $f$ and $\polygaussian[f]$, we obtain
\begin{align*}
    \begin{split}
        &\iiint_{\mathbb{R}^3\times\mathbb{R}^3\times\mathbb{R}_+}
        \polygaussian[f](t)
        \bigl\vert\ln\polygaussian[f](t)\bigr\vert
        \,\mathrm{d}I\mathrm{d}v\mathrm{d}x\\
        &\leq
        \mathcal{H}[f(t)]
        +2\iiint_{\mathbb{R}^3\times\mathbb{R}^3\times\mathbb{R}_+}
        \omega_\delta f(t)
        \,\mathrm{d}I\mathrm{d}v\mathrm{d}x+C_\delta
        \leq C_{T_\ast}.
    \end{split}
\end{align*}
Applying Jensen's inequality to \eqref{eq:polyatomic-mild-form-restarted} together with the preceding entropy comparison, we deduce
\begin{align*}
    \begin{split}
        \mathcal{H}[f(t)]
        &\leq e^{-\polyconst(t-s)}\mathcal{H}[f(s)]
        +\polyconst\int_s^t e^{-\polyconst(t-\tau)}
        \mathcal{H}\bigl[\polygaussian[f](\tau)\bigr]\,\mathrm{d}\tau\\
        &\leq e^{-\polyconst(t-s)}\mathcal{H}[f(s)]
        +\polyconst\int_s^t e^{-\polyconst(t-\tau)}
        \mathcal{H}[f(\tau)]\,\mathrm{d}\tau.
    \end{split}
\end{align*}
Subtracting $\mathcal{H}[f(s)]$ from both sides and applying Gr\"onwall's inequality, we conclude that
\begin{align*}
    \mathcal{H}[f(t)]\leq\mathcal{H}[f(s)],
    \qquad 0\leq s\leq t\leq T_\ast.
\end{align*}
This proves \eqref{eq:endpoint-entropy-dissipation} and completes the proof.
\end{proof}

\noindent\textbf{Acknowledgement.}
This work was supported by the National Research Foundation of Korea(NRF) grant funded by the Korea government(MSIT) (No.RS-2023-NR076676).

\medskip

\noindent\textbf{Use of Generative-AI tools declaration.}
In preparing this manuscript, the authors utilized ChatGPT to assist with English writing and literature search, and to check the correctness of the mathematical arguments. After reviewing all AI-generated suggestions, the authors assume full responsibility for the final content.

\bibliographystyle{abbrv}
\bibliography{ref}
\end{document}